\documentclass[11pt,reqno]{amsart}
\usepackage[a4paper,hmargin=30mm,vmargin=28mm]{geometry}
\usepackage{amsmath,amssymb,amsthm}
\usepackage[colorlinks=true,linkcolor=blue,citecolor=blue,urlcolor=blue]{hyperref}

\newtheorem{theorem}{Theorem}[section]
\newtheorem{lemma}[theorem]{Lemma}
\newtheorem{proposition}[theorem]{Proposition}
\newtheorem{corollary}[theorem]{Corollary}
\theoremstyle{definition}
\newtheorem{definition}[theorem]{Definition}
\newtheorem{example}[theorem]{Example}
\theoremstyle{remark}
\newtheorem{remark}[theorem]{Remark}
\numberwithin{equation}{section}
\newcommand{\II}{\mathrm{II}_1}
\newcommand{\IN}{\mathbb{N}}
\newcommand{\IC}{\mathbb{C}}
\newcommand{\IQ}{\mathbb{Q}}
\newcommand{\IF}{\mathbb{F}}
\newcommand{\FF}{\mathbb{F}_2}
\newcommand{\cA}{\mathcal{A}}
\newcommand{\cB}{\mathcal{B}}
\newcommand{\cD}{\mathcal{D}}
\newcommand{\cH}{\mathcal{H}}
\newcommand{\cL}{\mathcal{L}}
\newcommand{\cQ}{\mathcal{Q}}
\newcommand{\cR}{\mathcal{R}}
\newcommand{\cT}{\mathcal{T}}
\newcommand{\cU}{\mathcal{U}}
\newcommand{\cV}{\mathcal{V}}
\newcommand{\cN}{\mathcal{N}}
\newcommand{\cW}{\mathcal{W}}
\newcommand{\fA}{\mathfrak{A}}
\newcommand{\op}{\mathrm{op}}
\newcommand{\id}{\mathrm{id}}
\newcommand{\Tr}{\operatorname{Tr}}
\newcommand{\tr}{\operatorname{tr}}
\newcommand{\Ad}{\operatorname{Ad}}
\newcommand{\Aut}{\operatorname{Aut}}
\newcommand{\GL}{\operatorname{GL}}
\newcommand{\supp}{\operatorname{supp}}
\newcommand{\spn}{\operatorname{span}}
\newcommand{\re}{\operatorname{Re}}
\newcommand{\ot}{\mathbin{\overline{\otimes}}}
\newcommand{\bigot}{\mathop{\overline{\bigotimes}}}
\newcommand{\uc}{\sim_{u}}
\newcommand{\nuc}{\not\sim_{u}}
\newcommand{\aev}{\text{a.e.\ }}
\newcommand{\ip}[2]{\langle #1,#2\rangle}

\begin{document}

\title[Exactly two Cartan subalgebras]{A type $\II$ factor with exactly two
Cartan subalgebras up to unitary conjugacy\\[1mm]}

\begin{abstract}
We construct an action $\alpha$ of the free group $\IF_5$ on
$N=L^\infty(X)\ot R$, where $R$ is the hyperfinite type $\II$ factor, such
that the crossed product $M=N\rtimes_\alpha\IF_5$ is a type $\II$ factor with
separable predual which has exactly two Cartan subalgebras up to unitary
conjugacy. This gives a positive answer to a question of Peterson. More
generally, for every integer $n\geqslant 2$, we obtain a type $\II$ factor
with separable predual which has exactly $n$ Cartan subalgebras up to unitary
conjugacy. 
\end{abstract}
\author{Yanli Wang}
\address{School of Mathematical Sciences, Hebei Normal University, Shijiazhuang, Hebei, 050024, China}
\email{ylwangmathematics@outlook.com}

\keywords{Cartan subalgebra, unitary conjugacy, free group, crossed product,
hyperfinite factor}

\maketitle

\setcounter{tocdepth}{1}
\tableofcontents

\section{Introduction}

Let $M$ be a type $\II$ factor. A \emph{Cartan subalgebra} of $M$ is a maximal
abelian self-adjoint subalgebra (masa) $A\subseteq M$ whose normalizer
\[
\cN_M(A)=\{u\in\cU(M)\colon uAu^*=A\}
\]
generates $M$ as a von Neumann algebra. Feldman and Moore \cite{FM} proved
that a Cartan subalgebra $A\subseteq M$ corresponds to a countable
equivalence relation with a $2$-cocycle. Hence it is a basic problem to
classify the Cartan subalgebras of $M$. Two subalgebras $P,Q\subseteq M$ are
\emph{unitarily conjugate}, written $P\uc Q$, if $uPu^*=Q$ for some unitary
$u\in M$.

Connes, Feldman and Weiss \cite{CFW} proved that the hyperfinite type $\II$
factor $R$ has a unique Cartan subalgebra up to conjugacy by an automorphism.
Connes and Jones \cite{CJ} gave the first type $\II$ factor with two Cartan
subalgebras that are not conjugate by an automorphism. Voiculescu \cite{V}
proved that the free group factors have no Cartan subalgebra. Ozawa and Popa
\cite{OP} found the first type $\II$ factors with a unique Cartan subalgebra
up to unitary conjugacy. Popa and Vaes \cite{PV} proved that
$L^\infty(X)\rtimes\IF_n$ has a unique Cartan subalgebra up to unitary
conjugacy for every free ergodic probability measure-preserving action of
$\IF_n$. On the other hand, Speelman and Vaes \cite{SV} constructed type
$\II$ factors with uncountably many Cartan subalgebras up to unitary
conjugacy; see also \cite{S}.

The intermediate case is less understood. Peterson asked in his problem list
\cite{Pe} whether there is a type $\II$ factor with separable predual which
has exactly two Cartan subalgebras up to unitary conjugacy. This is the case
$n=2$ of the unitary conjugacy part of Problem II in Ioana's survey \cite{I}.
Krogager and Vaes \cite{KV} constructed type $\II$ factors with exactly two
group measure space decompositions up to unitary conjugacy. Their theorem
counts only the Cartan subalgebras that come from group measure space
decompositions. In this paper, we count all Cartan subalgebras and give a
positive answer to Peterson's question.

We now describe the construction. Let $V=(\mathbb{Z}/2\mathbb{Z})^3$ and identify $M_8(\IC)$ with
$B(\ell^2(V))$. Let $A_0$ and $B_0$ be the masas of $M_8(\IC)$ generated by
the translations and by the characters of $V$, respectively. Define
\begin{equation}\label{eq:1.1}
R=\bigot_{i\geqslant 1}M_8(\IC),\qquad
\cA=\bigot_{i\geqslant 1}A_0,\qquad
\cB=\bigot_{i\geqslant 1}B_0.
\end{equation}
Here the infinite tensor products are taken with respect to the normalized
traces. Let $\Gamma=\IF_5$ and let $\Gamma\curvearrowright(X,\mu)$ be a
Bernoulli shift. In Section \ref{sec:construction}, we define a
trace-preserving action $\alpha$ of $\Gamma$ on $N=L^\infty(X)\ot R$ which
extends the Bernoulli shift on $L^\infty(X)$. Define
\begin{equation}\label{eq:1.2}
M=N\rtimes_\alpha\Gamma,\qquad
A=L^\infty(X)\ot\cA,\qquad
B=L^\infty(X)\ot\cB.
\end{equation}
The following is our main result.

\begin{theorem}\label{thm:main}
The crossed product $M=N\rtimes_\alpha\Gamma$ is a type $\II$ factor with
separable predual. The subalgebras $A$ and $B$ are Cartan subalgebras of $M$
with $A\nuc B$. Moreover, every Cartan subalgebra $D$ of $M$ satisfies
\[
D\uc A\qquad\text{or}\qquad D\uc B.
\]
\end{theorem}

A modification of the construction gives any prescribed finite number of
classes.

\begin{theorem}\label{thm:n}
For every integer $n\geqslant 2$, there is a type $\II$ factor with separable
predual which has exactly $n$ Cartan subalgebras up to unitary conjugacy.
\end{theorem}

We make no claim about the number of Cartan subalgebras up to conjugacy by
an automorphism.

\subsection*{Outline of the proof}
The five generators $a,b,c,s_0,s_1$ of $\Gamma$ play three different roles.
The generators $a,b$ act only on $X$. Together with the dichotomy of Popa and
Vaes \cite{PV}, they reduce a Cartan subalgebra $D\subseteq M$ to a single
Cartan subalgebra $C\subseteq R$ (Sections
\ref{sec:reduction}--\ref{sec:gap}). The generator $c$ acts on $R$ by random
local symmetries. It forces $C$ to be a tensor product of copies of $A_0$ and
$B_0$ (Section \ref{sec:local}). The generators $s_0,s_1$ permute the tensor
positions. They force this product to be $\cA$ or $\cB$ (Section
\ref{sec:proof}).

In more detail, the proof of Theorem \ref{thm:main} consists of the
following steps. We indicate where each step is carried out.
\begin{enumerate}
\item[(S1)] \emph{$M$ is a $\II$ factor and $A,B$ are Cartan subalgebras}
(Lemma \ref{lem:factor}). This only uses that the Bernoulli shift is
essentially free and ergodic and that all automorphisms used in the
construction preserve $\cA$ and $\cB$.
\item[(S2)] \emph{Every Cartan subalgebra $D$ of $M$ can be unitarily
conjugated into $N$} (Proposition \ref{prop:intoN}). The theorem of Popa and
Vaes gives the intertwining $D\prec_MN$; a type I argument with a theorem of
Kadison upgrades the intertwining to a unitary conjugacy into $N$.
\item[(S3)] \emph{Disintegration.} A Cartan subalgebra $D\subseteq N$ of $M$
contains $L^\infty(X)$, hence it is a measurable field $(D_x)_{x\in X}$ of
masas of $R$. We prove that almost every $D_x$ is a Cartan subalgebra of $R$
and that the field is equivariant up to unitary conjugacy:
$D_{gx}\uc\theta(g,x)(D_x)$, where $\theta$ is the cocycle defining $\alpha$
(Lemma \ref{lem:fiber}).
\item[(S4)] \emph{A numerical invariant for unitary conjugacy in $R$}
(Lemma \ref{lem:dn}). To two Cartan subalgebras $C,F\subseteq R$ we attach
numbers $d_n(C,F)\in[0,2]$ that only see the tensor positions $\geqslant n$.
We prove the dichotomy: $d_n(C,F)\to 0$ if $C\uc F$, and $d_n(C,F)\geqslant 1$
for all $n$ if $C\nuc F$.
\item[(S5)] \emph{The fibers are constant up to unitary conjugacy} (Lemma
\ref{lem:gap}). The generators $a,b$ act trivially on $R$, so
$D_{hx}\uc D_x$ for $h\in\langle a,b\rangle$. The spectral gap of the
Bernoulli action of $\IF_2$ and the invariant of (S4) give one Cartan
subalgebra $C\subseteq R$ with $D_x\uc C$ for almost every $x$. By (S3),
$C$ is invariant up to unitary conjugacy under almost all local symmetries
$\beta_k$ and under the two permutations $\pi_0,\pi_1$ (Corollary
\ref{cor:C}).
\item[(S6)] \emph{Local symmetries force a product form} (Proposition
\ref{prop:local}). This is the main new argument. Expanding in the basis of
Weyl unitaries, the condition $\beta_k(C)\uc C$ for almost every $k$ yields
an isotropic subspace $\cL$ of a symplectic $\mathbb{Z}/2\mathbb{Z}$-vector space that is
invariant under $\GL_3(\FF)$ at every tensor position. Linear algebra over
$\mathbb{Z}/2\mathbb{Z}$ shows that such a subspace is, position by position, of ``translation
type'' or of ``character type''. Hence $C\uc P_\varepsilon=
\bigot_i\varepsilon_i$ with $\varepsilon_i\in\{A_0,B_0\}$.
\item[(S7)] \emph{Permutations force a constant sequence} (Section
\ref{sec:proof}). Two product algebras $P_\varepsilon$, $P_{\varepsilon'}$
are unitarily conjugate if and only if $\varepsilon$ and $\varepsilon'$
differ at finitely many positions. Invariance under $\pi_0$ and $\pi_1$ then
forces $\varepsilon$ to be eventually constant, that is, $C\uc\cA$ or
$C\uc\cB$. Finally, unitary conjugacy of the fibers is lifted to unitary
conjugacy in $M$ (Lemma \ref{lem:lift}).
\end{enumerate}

\subsection*{Conventions}
All von Neumann algebras are assumed to have separable predual, and all
Hilbert spaces are separable. All measure spaces are standard probability
spaces. Inner products are linear in the first variable. Statements about
points $x\in X$ are understood to hold almost everywhere, and we freely
discard countably many null sets. We write $\IN=\{1,2,3,\ldots\}$.

\section{Preliminaries}\label{sec:pre}

This section collects the definitions and the standard facts that are used
in the paper. The reader who is familiar with type $\II$ factors can skip
Sections \ref{ss:tracial}--\ref{ss:crossed} and return to them when needed.
General references are \cite{AP,KR,T}.

\subsection{Tracial von Neumann algebras}\label{ss:tracial}
A \emph{tracial von Neumann algebra} $(M,\tau)$ is a von Neumann algebra $M$
with a faithful normal tracial state $\tau$; thus $\tau(xy)=\tau(yx)$,
$\tau(x^*x)\geqslant 0$ with equality only for $x=0$, $\tau(1)=1$ and $\tau$
is continuous on bounded sets for the strong operator topology. Such an $M$ is
a \emph{finite} von Neumann algebra. We write
\[
\ip{x}{y}=\tau(y^*x),\qquad \|x\|_2=\tau(x^*x)^{1/2}\qquad(x,y\in M),
\]
and we denote by $L^2(M)$ the completion of $M$ for $\|\cdot\|_2$. We regard
$M$ as a dense subspace of $L^2(M)$. The algebra $M$ acts on $L^2(M)$ by left
and by right multiplication, and
\begin{equation}\label{eq:2norm}
\|axb\|_2\leqslant\|a\|\,\|x\|_2\,\|b\|\qquad(a,b\in M,\ x\in M),
\end{equation}
where $\|\cdot\|$ is the operator norm. We denote by $\cU(M)$ the group of
unitaries of $M$ and by $(M)_1$ the closed unit ball of $M$ for the operator
norm. An element $x$ with $\|x\|\leqslant 1$ is called a \emph{contraction}.
Note that $\|x\|_2\leqslant\|x\|$ and that $\|u\|_2=1$ for every unitary $u$.

We use the following standard facts.
\begin{enumerate}
\item[(F1)] On $(M)_1$, the topology of $\|\cdot\|_2$ coincides with the
strong operator topology of $M\subseteq B(L^2(M))$, and $(M)_1$ is complete
for $\|\cdot\|_2$. Hence, if $x_k\in(M)_1$ and $x_k\to\xi$ in $L^2(M)$, then
$\xi\in(M)_1$.
\item[(F2)] If $M_0\subseteq M$ is a unital $*$-subalgebra which generates
$M$ as a von Neumann algebra, then $(M_0)_1$ is $\|\cdot\|_2$-dense in
$(M)_1$. This is Kaplansky's density theorem combined with (F1). In
particular $M_0$ is dense in $L^2(M)$.
\end{enumerate}

Let $Q\subseteq M$ be a von Neumann subalgebra (always with the same unit
unless said otherwise). Then $L^2(Q)$ is a closed subspace of $L^2(M)$. Let
$e_Q$ be the orthogonal projection of $L^2(M)$ onto $L^2(Q)$. It maps $M$
into $Q$, and its restriction
\[
E_Q\colon M\to Q
\]
is the unique \emph{trace-preserving conditional expectation} of $M$ onto
$Q$. It is characterized by $\tau(E_Q(x)y)=\tau(xy)$ for $x\in M$, $y\in Q$.
We shall use the following properties.
\begin{enumerate}
\item[(E1)] $E_Q$ is unital, normal, completely positive, and
$E_Q(axb)=aE_Q(x)b$ for $a,b\in Q$, $x\in M$.
\item[(E2)] $\|E_Q(x)\|\leqslant\|x\|$ and $\|E_Q(x)\|_2\leqslant\|x\|_2$.
Moreover $\|x\|_2^2=\|E_Q(x)\|_2^2+\|x-E_Q(x)\|_2^2$.
\item[(E3)] If $Q\subseteq P\subseteq M$, then $E_QE_P=E_Q$.
\item[(E4)] If $\sigma$ is a trace-preserving automorphism of $M$, then
$E_{\sigma(Q)}=\sigma E_Q\sigma^{-1}$. In particular, for a unitary $u\in M$,
\[
E_{uQu^*}(x)=u\,E_Q(u^*xu)\,u^*\qquad(x\in M).
\]
\item[(E5)] $Q=\{x\in M\colon x\in L^2(Q)\}$. Indeed, if $x\in M$ lies in
$L^2(Q)$, then $x=e_Q(x)=E_Q(x)\in Q$.
\end{enumerate}
Property (E4) holds because $\sigma E_Q\sigma^{-1}$ is a trace-preserving
conditional expectation onto $\sigma(Q)$. The following consequence of (E5)
and (F2) is used several times.

\begin{lemma}\label{lem:dense}
Let $P\subseteq M$ be a von Neumann subalgebra of a tracial von Neumann
algebra. If $P$ is dense in $L^2(M)$, then $P=M$.
\end{lemma}

\begin{proof}
If $P$ is dense in $L^2(M)$, then $L^2(P)=L^2(M)$, and (E5) gives
$P=M\cap L^2(P)=M$.
\end{proof}

\subsection{Type $\II$ factors and the hyperfinite factor}\label{ss:R}
A \emph{factor} is a von Neumann algebra with center $\IC 1$. A \emph{type
$\II$ factor} is an infinite-dimensional factor which has a faithful normal
tracial state. The trace of a type $\II$ factor is unique.

Let $d\geqslant 2$ and let $\tr$ be the normalized trace on $M_d(\IC)$. For
$n\leqslant m$ consider the matrix algebra
$M_d(\IC)^{\otimes[n,m]}=\bigotimes_{i=n}^mM_d(\IC)$ with its normalized
trace. The algebraic infinite tensor product
$R_0=\bigcup_{m}M_d(\IC)^{\otimes[1,m]}$ carries the tracial state
$\tau=\tr\otimes\tr\otimes\cdots$. The \emph{hyperfinite type $\II$ factor}
is the von Neumann algebra
\[
R=\bigot_{i\geqslant 1}M_d(\IC)
\]
generated by $R_0$ in the GNS representation of $\tau$. By a theorem of
Murray and von Neumann \cite{MvN}, it does not depend on $d$ up to
isomorphism. In this
paper $d=8$ (and $d=8^r$ in Section \ref{sec:n}). We use the following
notation and facts.
\begin{itemize}
\item For $n\leqslant m$, $R_{[n,m]}\subseteq R$ is the copy of
$M_d(\IC)^{\otimes[n,m]}$ on the tensor positions $n,\ldots,m$, and
$R_{\geqslant n}$ is the von Neumann algebra generated by
$\bigcup_{m\geqslant n}R_{[n,m]}$. We have
$R=R_{[1,n-1]}\ot R_{\geqslant n}$ and therefore
\begin{equation}\label{eq:tailcomm}
R_{[1,n-1]}'\cap R=R_{\geqslant n}.
\end{equation}
\item By (F2), $\bigcup_{m\geqslant n}R_{[n,m]}$ is $\|\cdot\|_2$-dense in
$R_{\geqslant n}$. Since $E_{R_{[n,m]}}(y)$ is the closest point to $y$ in
$L^2(R_{[n,m]})$, we get
\begin{equation}\label{eq:martingale}
\|E_{R_{[n,m]}}(y)-y\|_2\longrightarrow 0\quad(m\to\infty)\qquad
(y\in R_{\geqslant n}).
\end{equation}
\item If $Q_i\subseteq M_d(\IC)$ are unital $*$-subalgebras, then
$\bigot_iQ_i\subseteq R$ denotes the von Neumann algebra generated by the
elementary tensors $x_1\otimes\cdots\otimes x_m\otimes 1\otimes\cdots$ with
$x_i\in Q_i$. Its conditional expectation satisfies
\begin{equation}\label{eq:Eprod}
E_{\bigot_iQ_i}(x_1\otimes\cdots\otimes x_m\otimes 1\otimes\cdots)
=E_{Q_1}(x_1)\otimes\cdots\otimes E_{Q_m}(x_m)\otimes 1\otimes\cdots.
\end{equation}
Indeed, the right-hand side lies in $\bigot_iQ_i$, and it has the same
inner products as the left-hand argument against all elementary tensors of
$\bigot_iQ_i$, which span a dense subspace of $L^2(\bigot_iQ_i)$.
\item Every family $(\sigma_i)_{i\geqslant 1}$ of automorphisms of
$M_d(\IC)$ defines a trace-preserving automorphism
$\bigotimes_i\sigma_i$ of $R$, and every permutation $\pi$ of $\IN$ defines a
trace-preserving automorphism of $R$, again denoted by $\pi$, which moves the
tensor factor at position $i$ to position $\pi(i)$. Indeed, both maps are
trace-preserving $*$-automorphisms of $R_0$, hence they extend to unitaries
of $L^2(R)$ that implement automorphisms of $R$.
\end{itemize}

\begin{lemma}\label{lem:unitaries}
For every $u\in\cU(R)$ and every $\delta>0$ there are $n\geqslant 1$ and
$v\in\cU(R_{[1,n]})$ with $\|u-v\|_2<\delta$.
\end{lemma}

\begin{proof}
By \eqref{eq:martingale}, there is $n$ such that $y=E_{R_{[1,n]}}(u)$
satisfies $\|y-u\|_2<\delta/3$; note that $\|y\|\leqslant 1$. Since
$R_{[1,n]}$ is a matrix algebra, $y$ has a polar decomposition $y=v|y|$ with
$v\in\cU(R_{[1,n]})$. For real $s\geqslant 0$ we have $|s-1|\leqslant|s^2-1|$.
By functional calculus,
\[
\|y-v\|_2=\||y|-1\|_2\leqslant\||y|^2-1\|_2=\|y^*y-u^*u\|_2
\leqslant\|y^*(y-u)\|_2+\|(y-u)^*u\|_2\leqslant 2\|y-u\|_2.
\]
Hence $\|u-v\|_2\leqslant 3\|y-u\|_2<\delta$.
\end{proof}

\subsection{Masas, normalizers and Cartan subalgebras}\label{ss:cartan}
Let $Q$ be a von Neumann algebra. A \emph{masa} in $Q$ is an abelian von
Neumann subalgebra $D\subseteq Q$ which is maximal among abelian
subalgebras; equivalently $D'\cap Q=D$, where
$D'\cap Q=\{y\in Q\colon yd=dy\text{ for all }d\in D\}$ is the relative
commutant. The \emph{normalizer} of $D$ in $Q$ is the group
\[
\cN_Q(D)=\{u\in\cU(Q)\colon uDu^*=D\}.
\]
Since $\cN_Q(D)$ is a group, its linear span is a unital $*$-algebra, and
$\cN_Q(D)''$ is the strong closure of this span.

\begin{definition}\label{def:cartan}
Let $Q$ be a tracial von Neumann algebra. A \emph{Cartan subalgebra} of $Q$
is a masa $D\subseteq Q$ with $\cN_Q(D)''=Q$.
\end{definition}

Two subalgebras $P,Q_1\subseteq Q$ are \emph{unitarily conjugate in $Q$},
written $P\uc Q_1$, if there is $u\in\cU(Q)$ with $uPu^*=Q_1$. They are
\emph{conjugate by an automorphism} if $\sigma(P)=Q_1$ for some automorphism
$\sigma$ of $Q$. Unitary conjugacy is an equivalence relation, and it is
preserved by automorphisms: if $P\uc Q_1$ via $u$ and $\sigma\in\Aut(Q)$, then
$\sigma(P)\uc\sigma(Q_1)$ via $\sigma(u)$. A unitary conjugate and an
automorphic image of a Cartan subalgebra is again a Cartan subalgebra.

\begin{example}\label{ex:matrix}
In $M_d(\IC)$, an abelian $*$-subalgebra has dimension at most $d$, and it is
a masa if and only if its dimension is $d$. Every masa of $M_d(\IC)$ is
unitarily conjugate to the diagonal subalgebra, and it is a Cartan
subalgebra.
\end{example}

\begin{lemma}\label{lem:masa-product}
Let $Q_i\subseteq M_d(\IC)$ be masas $(i\geqslant 1)$. Then
$P=\bigot_iQ_i$ is a masa in $R=\bigot_iM_d(\IC)$.
\end{lemma}

\begin{proof}
Clearly $P$ is abelian. Let $y\in P'\cap R$ and put
$P_n=Q_1\otimes\cdots\otimes Q_n\subseteq R_{[1,n]}$. Since
$P_n\subseteq R_{[1,n]}$, property (E1) gives, for $d\in P_n$,
\[
d\,E_{R_{[1,n]}}(y)=E_{R_{[1,n]}}(dy)=E_{R_{[1,n]}}(yd)=E_{R_{[1,n]}}(y)\,d.
\]
Now $P_n$ is an abelian subalgebra of dimension $d^n$ of
$R_{[1,n]}\cong M_{d^n}(\IC)$, hence a masa (Example \ref{ex:matrix}). Thus
$E_{R_{[1,n]}}(y)\in P_n\subseteq P$. By \eqref{eq:martingale},
$E_{R_{[1,n]}}(y)\to y$ in $\|\cdot\|_2$. Hence $y\in L^2(P)$, and $y\in P$
by (E5).
\end{proof}

We recall the theorem of Connes, Feldman and Weiss in the form in which we
use it. By \cite{FM}, a Cartan subalgebra of a type $\II$ factor corresponds
to an ergodic countable probability measure-preserving equivalence relation
with a $2$-cocycle. If the factor is $R$, the relation is amenable; by
\cite{CFW} it is then the unique ergodic hyperfinite relation of type
$\II$, and its $2$-cohomology is trivial. Consequently:

\begin{theorem}[{\cite{CFW}}]\label{thm:CFW}
If $C_1$ and $C_2$ are Cartan subalgebras of the hyperfinite type $\II$
factor $R$, then there is an automorphism $\sigma$ of $R$ with
$\sigma(C_1)=C_2$.
\end{theorem}

\subsection{Crossed products}\label{ss:crossed}
Let $(N,\tau)$ be a tracial von Neumann algebra and let
$\alpha\colon\Gamma\to\Aut(N)$ be a trace-preserving action of a countable
group. The \emph{crossed product} $M=N\rtimes_\alpha\Gamma$ is the von
Neumann algebra on $L^2(N)\otimes\ell^2(\Gamma)$ generated by a copy of $N$
and by unitaries $(U_g)_{g\in\Gamma}$ such that
\begin{equation}\label{eq:covariance}
U_gU_h=U_{gh},\qquad U_gyU_g^*=\alpha_g(y)\qquad(g,h\in\Gamma,\ y\in N).
\end{equation}
The finite sums $\sum_gy_gU_g$ with $y_g\in N$ form a strongly dense
$*$-subalgebra, and $\tau(\sum_gy_gU_g)=\tau(y_e)$ is a faithful normal
tracial state on $M$. Hence $E_N(\sum_gy_gU_g)=y_e$, the subspaces
$L^2(N)U_g$ are pairwise orthogonal and
\[
L^2(M)=\bigoplus_{g\in\Gamma}L^2(N)U_g.
\]
Every $y\in M$ has
\emph{Fourier coefficients}
\[
y_g=E_N(yU_g^*)\in N\qquad(g\in\Gamma),\qquad
y=\sum_{g\in\Gamma}y_gU_g,
\]
where the series converges in $\|\cdot\|_2$ and
$\|y\|_2^2=\sum_g\|y_g\|_2^2$. In particular $y=0$ if and only if all $y_g$
vanish. Multiplying a Fourier series by elements of $N$ gives
\begin{equation}\label{eq:fourier-mult}
(ay)_g=a\,y_g,\qquad(ya)_g=y_g\,\alpha_g(a)\qquad(a\in N,\ y\in M),
\end{equation}
because $yaU_g^*=yU_g^*\alpha_g(a)$. Moreover, since
$U_g(y_hU_h)U_g^*=\alpha_g(y_h)U_{ghg^{-1}}$, we have
\begin{equation}\label{eq:EN-equiv}
E_N(U_gyU_g^*)=\alpha_g(E_N(y))\qquad(y\in M,\ g\in\Gamma).
\end{equation}

\subsection{Intertwining by bimodules}\label{ss:intertwining}
Let $(M,\tau)$ be a tracial von Neumann algebra. Let $1_P,1_Q\in M$ be
projections and let $P\subseteq 1_PM1_P$ and $Q\subseteq 1_QM1_Q$ be von
Neumann subalgebras with units $1_P$ and $1_Q$.

\begin{definition}[Popa]\label{def:prec}
We write $P\prec_MQ$, and say that \emph{a corner of $P$ embeds into $Q$
inside $M$}, if there are projections $p\in P$, $q\in Q$, a normal
$*$-homomorphism $\psi\colon pPp\to qQq$ and a nonzero partial isometry
$v\in qMp$ such that
\begin{equation}\label{eq:intertwine}
vd=\psi(d)v\qquad(d\in pPp).
\end{equation}
Otherwise we write $P\nprec_MQ$.
\end{definition}

\begin{remark}\label{rem:normalize}
Let $p,q,\psi,v$ be as in Definition \ref{def:prec}.
\begin{enumerate}
\item Taking adjoints in \eqref{eq:intertwine}, applied to $d^*$, gives
$dv^*=v^*\psi(d)$. Hence, for $d\in pPp$,
\[
v^*v\,d=v^*\psi(d)v=d\,v^*v,\qquad vv^*\,\psi(d)=vdv^*=\psi(d)\,vv^*.
\]
Thus $v^*v\in(pPp)'\cap pMp$ and $vv^*\in\psi(pPp)'\cap qMq$.
\item Since $v=v\,p$ and $vp=\psi(p)v$, we may replace $q$ by $\psi(p)$.
Hence we may always assume that $\psi$ is unital, that is, $\psi(p)=q$.
\item Suppose that $P$ is abelian and a masa in $1_PM1_P$. Then $pPp=Pp$ is a
masa in $pMp$, so $p_1=v^*v\in Pp$ by (1). Restricting $\psi$ to $Pp_1$ and
replacing $q$ by $\psi(p_1)$, we may assume in addition that $v^*v=p$.
\item If $p'\in P$ is a nonzero projection and $p'Pp'\prec_MQ$, then
$P\prec_MQ$, because every projection of $p'Pp'$ is a projection of $P$.
\end{enumerate}
\end{remark}

The following criterion is Popa's intertwining theorem.

\begin{theorem}[{\cite[Theorem 2.1 and Corollary 2.3]{P2}}; see also
{\cite[Definition 2.1]{PV}}]\label{thm:popa}
Let $P\subseteq 1_PM1_P$ and $Q\subseteq 1_QM1_Q$ be as above. Then
$P\nprec_MQ$ if and only if there is a sequence $u_j\in\cU(P)$ such that
\begin{equation}\label{eq:popa}
\|E_Q(xu_jy)\|_2\longrightarrow 0\qquad(x\in 1_QM1_P,\ y\in 1_PM1_Q).
\end{equation}
\end{theorem}

Here $E_Q$ is the trace-preserving conditional expectation of $1_QM1_Q$ onto
$Q$. In general one obtains a net $(u_j)$; since $M$ has separable predual,
a sequence suffices. If $Q=qQ_0q$ for a von Neumann subalgebra
$Q_0\subseteq M$ and a projection $q\in Q_0$, then
\begin{equation}\label{eq:corner-exp}
E_{qQ_0q}(qyq)=q\,E_{Q_0}(y)\,q\qquad(y\in M),
\end{equation}
because the right-hand side lies in $qQ_0q$ and has the same inner products
with all elements of $qQ_0q$.

For Cartan subalgebras, intertwining is the same as unitary conjugacy.

\begin{lemma}[{\cite[Theorem A.1]{P1}}]\label{lem:cartan}
Let $P$ and $Q$ be Cartan subalgebras of a type $\II$ factor $M$. Then
$P\prec_MQ$ if and only if $P\uc Q$.
\end{lemma}

The implication from right to left is trivial: if $uPu^*=Q$, take $p=q=1$,
$v=u$ and $\psi=\Ad u$. The converse is Popa's theorem. We shall use it in
the following form.

\begin{lemma}\label{lem:corner}
Let $P$ and $Q$ be Cartan subalgebras of a type $\II$ factor $M$. Suppose
that there is a nonzero partial isometry $v\in M$ such that
\begin{equation}\label{eq:corner-conj}
v^*v\in P,\qquad vv^*\in Q,\qquad vPv^*=Qvv^*.
\end{equation}
Then $P\uc Q$.
\end{lemma}

\begin{proof}
Put $p=v^*v\in P$ and $q=vv^*\in Q$, and define $\psi\colon Pp\to Qq$ by
$\psi(d)=vdv^*$. Since $v^*v=p$ commutes with $P$, the map $\psi$ is a normal
$*$-homomorphism: $\psi(d)\psi(d')=vdv^*vd'v^*=vdd'v^*$ for $d,d'\in Pp$.
Moreover $\psi(d)v=vdv^*v=vd$ for $d\in Pp$. Hence $P\prec_MQ$, and Lemma
\ref{lem:cartan} gives $P\uc Q$.
\end{proof}

\subsection{Relative amenability and the theorem of Popa and Vaes}
\label{ss:PV}
Let $Q\subseteq M$ be a von Neumann subalgebra of a tracial von Neumann
algebra. \emph{Jones' basic construction} $\langle M,e_Q\rangle$ is the von
Neumann algebra on $L^2(M)$ generated by $M$ (acting by left multiplication)
and by the projection $e_Q$. A von Neumann algebra $P$ is \emph{amenable} if
there is a $P$-central state on $B(\cH)$ for one (equivalently every) normal
faithful representation $P\subseteq B(\cH)$; every abelian von Neumann
algebra is amenable. Following Ozawa and Popa \cite[Section 2.2]{OP}, a von
Neumann subalgebra $P\subseteq M$ is \emph{amenable relative to $Q$ inside
$M$} if there is a state $\varphi$ on $\langle M,e_Q\rangle$ such that
\[
\varphi(yT)=\varphi(Ty)\quad(y\in P,\ T\in\langle M,e_Q\rangle),\qquad
\varphi|_M=\tau.
\]
An amenable subalgebra is amenable relative to every $Q$.

\begin{theorem}[{\cite[Theorem 1.6]{PV}}]\label{thm:PV}
Let $\Gamma$ be a free group, let $\Gamma\curvearrowright(N,\tau)$ be an
arbitrary trace-preserving action on a tracial von Neumann algebra and let
$M=N\rtimes\Gamma$. Let $P\subseteq M$ be a von Neumann subalgebra that is
amenable relative to $N$. Then $P\prec_MN$, or $\cN_M(P)''$ is amenable
relative to $N$.
\end{theorem}

\subsection{Partial normalizers}\label{ss:dye}
Let $D$ be a masa in a tracial von Neumann algebra $Q$. A \emph{partial
normalizer} of $D$ is a partial isometry $v\in Q$ such that
\[
v^*v\in D,\qquad vv^*\in D,\qquad vDv^*=Dvv^*.
\]
Note that then also $v^*Dv=Dv^*v$: indeed
$v^*Dv=v^*(Dvv^*)v=v^*(vDv^*)v=Dv^*v$, since $v^*v\in D$.

The following lemma is well known and goes back to Dye\cite{D}.
\begin{lemma}\label{lem:dye}
Every partial normalizer of $D$ belongs to $\cN_Q(D)''$.
\end{lemma}

\subsection{Measurable fields of subalgebras}\label{ss:direct}
Let $(X,\mu)$ be a standard probability space, $Z=L^\infty(X,\mu)$ and let
$(R,\tau)$ be a tracial von Neumann algebra with separable predual. We
identify
\[
N=Z\ot R=L^\infty(X,R)=\int_X^\oplus R\,d\mu(x),\qquad
L^2(N)=L^2(X,L^2(R)),
\]
where $L^\infty(X,R)$ is the algebra of (classes of) bounded functions
$F\colon X\to R$ such that $x\mapsto\ip{F(x)\xi}{\eta}$ is measurable for all
$\xi,\eta\in L^2(R)$. The trace of $N$ is $\tau_N(F)=\int_X\tau(F(x))\,d\mu(x)$,
so that
\begin{equation}\label{eq:fiber-norm}
\|F\|_2^2=\int_X\|F(x)\|_2^2\,d\mu(x)\qquad(F\in N).
\end{equation}
The center of $N$ is $Z\ot Z(R)$; in particular it equals $Z$ if $R$ is a
factor. A \emph{field of von Neumann subalgebras} $x\mapsto D_x\subseteq R$
is \emph{measurable} if $x\mapsto\ip{e_{D_x}\xi}{\eta}$ is measurable for all
$\xi,\eta\in L^2(R)$; equivalently, $x\mapsto\tau(E_{D_x}(a)b)$ is
measurable for all $a,b\in R$. The next proposition is standard direct
integral theory; see \cite[Chapter IV.8]{T} and
\cite[Section 1.1 and Lemma 1.12]{S}. We include a proof in our tracial
setting for the convenience of the reader.

\begin{proposition}\label{prop:fields}
Let $D\subseteq N$ be a von Neumann subalgebra with $Z\subseteq D$. Let
$\cD_0\subseteq D$ be a countable unital $*$-subalgebra over the field
$\IQ(i)$ such that $\cD_0$ and $Z$ generate $D$. For $x\in X$, let
\[
D_x=\{d(x)\colon d\in\cD_0\}''\subseteq R.
\]
Then the following hold.
\begin{enumerate}
\item The field $x\mapsto D_x$ is measurable, and for $F\in N$ we have
$F\in D$ if and only if $F(x)\in D_x$ for almost every $x$. In particular,
up to null sets, the field $(D_x)$ does not depend on the choice of $\cD_0$,
and if $(d_n)$ is any sequence which generates $D$ together with $Z$, then
$D_x=\{d_n(x)\colon n\geqslant 1\}''$ for almost every $x$.
\item $E_D(F)(x)=E_{D_x}(F(x))$ for $F\in N$ and almost every $x$.
\item If $u\in\cU(D)$, then $u(x)\in\cU(D_x)$ for almost every $x$.
\item If $D$ is abelian, then $D_x$ is abelian for almost every $x$.
\item If $D$ is a masa in $N$, then $D_x$ is a masa in $R$ for almost every
$x$.
\item If $\cQ\subseteq R$ is a von Neumann subalgebra and $D=Z\ot\cQ$, then
$D_x=\cQ$ for almost every $x$. If $\cQ$ is a masa in $R$, then $Z\ot\cQ$ is
a masa in $N$.
\end{enumerate}
\end{proposition}

We write $D=\int_X^\oplus D_x\,d\mu(x)$ and call $D_x$ the \emph{fibers} of
$D$.

\begin{proof}
Fix representatives of the countably many elements of $\cD_0$. After
discarding a null set, the map $d\mapsto d(x)$ is a unital
$*$-homomorphism of $\IQ(i)$-algebras $\cD_0\to R$ for every $x$. Hence
$\cD_0(x)=\{d(x)\colon d\in\cD_0\}$ is a unital $*$-algebra over $\IQ(i)$,
and its complex span is a unital $*$-algebra generating $D_x$. By (F2),
\begin{equation}\label{eq:Hx}
H_x:=\overline{\{d(x)\colon d\in\cD_0\}}^{\|\cdot\|_2}=L^2(D_x).
\end{equation}

(1) and (2). Let $e(x)=e_{D_x}$ be the projection of $L^2(R)$ onto $H_x$.
Applying the Gram--Schmidt procedure to an enumeration of the vectors
$d(x)$, $d\in\cD_0$, we see that $x\mapsto e(x)$ is measurable. Let $e$ be
the projection on $L^2(X,L^2(R))$ given by $(e\xi)(x)=e(x)\xi(x)$. We claim
that $e=e_D$. First, the $Z$-linear span of $\cD_0$ is a unital
$*$-subalgebra generating $D$, hence it is dense in $L^2(D)$ by (F2). Every
element $\sum_kz_kd_k$ of this span satisfies
$(\sum_kz_kd_k)(x)=\sum_kz_k(x)d_k(x)\in H_x$. Hence
$L^2(D)\subseteq eL^2(N)$. Conversely, let $\xi\in eL^2(N)$ be orthogonal to
$L^2(D)$. For $z\in Z$ and $d\in\cD_0$,
\[
0=\ip{\xi}{zd}=\int_X\overline{z(x)}\,\ip{\xi(x)}{d(x)}\,d\mu(x).
\]
Since $z$ is arbitrary, $\ip{\xi(x)}{d(x)}=0$ for almost every $x$ and all
$d\in\cD_0$. Thus $\xi(x)\perp H_x$, while $\xi(x)\in H_x$. So $\xi=0$, and
the claim $e=e_D$ is proved.

Since $E_D$ is the restriction of $e_D$ to $N$, we get
$E_D(F)(x)=e(x)F(x)=E_{D_x}(F(x))$, which is (2). Moreover, by (E5), an
element $F\in N$ lies in $D$ if and only if $eF=F$, if and only if
$F(x)\in H_x=L^2(D_x)$ for almost every $x$, if and only if $F(x)\in D_x$
for almost every $x$, by (E5) again. This proves the first statement of (1).
If $\cD_0'$ is another choice, with fibers $D_x'$, then every $d\in\cD_0'$
lies in $D$, hence $d(x)\in D_x$ for almost every $x$, and so
$D_x'\subseteq D_x$; by symmetry $D_x'=D_x$ for almost every $x$. For a
generating sequence $(d_n)$ we may take for $\cD_0$ the $*$-algebra over
$\IQ(i)$ generated by the $d_n$, and then $D_x=\{d_n(x)\colon n\}''$.

(3) If $u\in\cU(D)$, then $u(x)\in D_x$ by (1), and $u^*u=uu^*=1$ gives
$u(x)^*u(x)=u(x)u(x)^*=1$ for almost every $x$.

(4) If $D$ is abelian, then $d(x)d'(x)=d'(x)d(x)$ for all $d,d'\in\cD_0$ and
almost every $x$, so the generators of $D_x$ commute.

(5) Let $D$ be a masa in $N$. By (4), $D_x$ is abelian. Enumerate the
elements of $\cD_0$ of norm at most $1$ as $(d_n)_{n\geqslant 1}$; they
still generate $D_x$. Let $L_n(x)$ and $R_n(x)$ be the operators of left
and right multiplication by $d_n(x)$ on $L^2(R)$, and define
\[
T(x)=\sum_{n\geqslant 1}2^{-n}\big(L_n(x)-R_n(x)\big)^*\big(L_n(x)-R_n(x)\big).
\]
Then $0\leqslant T(x)\leqslant 4$, the field $x\mapsto T(x)$ is measurable,
and
\[
\ker T(x)=\{\xi\in L^2(R)\colon d_n(x)\xi=\xi d_n(x)\text{ for all }n\}.
\]
Let $q(x)$ be the projection onto $\ker T(x)$. Since
$(1-T(x)/4)^k\to q(x)$ strongly as $k\to\infty$, the field $x\mapsto q(x)$
is measurable. The set of $a\in R$ with $a\xi=\xi a$ is a strongly closed
subalgebra of $R$ for every $\xi$, and $\{d_n(x)\}$ is self-adjoint. Hence
\[
\ker T(x)=\{\xi\in L^2(R)\colon u\xi u^*=\xi\text{ for all }u\in\cU(D_x)\}
\]
is the space of fixed vectors of the unitary representation
$u\mapsto(\xi\mapsto u\xi u^*)$ of $\cU(D_x)$. For such a representation,
the projection of a vector $\xi$ onto the fixed vectors is the element of
minimal norm in the closed convex hull of the orbit of $\xi$. Let $y\in R$.
The convex hull of $\{uyu^*\colon u\in\cU(D_x)\}$ lies in the ball of radius
$\|y\|$ of $R$, which is $\|\cdot\|_2$-closed by (F1). Hence
\[
F_y(x):=q(x)y\in R,\qquad\|F_y(x)\|\leqslant\|y\|,\qquad
F_y(x)\in D_x'\cap R.
\]
Thus $F_y\in N$. Let $d\in D$. By (1), $d(x)\in D_x$, so
$F_y(x)d(x)=d(x)F_y(x)$ for almost every $x$. Hence $F_y\in D'\cap N=D$, and
by (1) again, $q(x)y=F_y(x)\in D_x$ for almost every $x$. Apply this to all
$y$ in a countable $\|\cdot\|_2$-dense subset $\cR_0$ of $R$. For almost
every $x$ we obtain $q(x)y\in L^2(D_x)$ for all $y\in\cR_0$, and by
continuity $q(x)L^2(R)\subseteq L^2(D_x)$. If now $a\in D_x'\cap R$, then
$a=q(x)a\in L^2(D_x)$, so $a\in D_x$ by (E5). Hence $D_x'\cap R=D_x$.

(6) Let $\cQ_0$ be a countable unital $*$-algebra over $\IQ(i)$ generating
$\cQ$. Then $\cD_0=1\otimes\cQ_0$ and $Z$ generate $Z\ot\cQ$, and
$D_x=\cQ_0''=\cQ$ for every $x$. Suppose that $\cQ$ is a masa in $R$, and
let $F\in(Z\ot\cQ)'\cap N$. Then $F(x)$ commutes with $\cQ_0$ for almost
every $x$, so $F(x)\in\cQ'\cap R=\cQ=D_x$. By (1), $F\in Z\ot\cQ$.
\end{proof}

We shall also use the following elementary fact about direct integrals of
Hilbert spaces.

\begin{lemma}\label{lem:fiber-dense}
Let $\cH$ be a separable Hilbert space and let $(F_k)_{k\geqslant 1}$ be a
sequence in $L^2(X,\cH)$ whose linear span is dense. Then, for almost every
$x\in X$, the linear span of $\{F_k(x)\colon k\geqslant 1\}$ is dense in
$\cH$.
\end{lemma}

\begin{proof}
Let $(\xi_l)_{l\geqslant 1}$ be a dense sequence in $\cH$. Fix $l$. The
constant function $1\otimes\xi_l$ is a limit in $L^2(X,\cH)$ of a sequence
$(G_j)$ in the span of the $F_k$. Passing to a subsequence, $G_j(x)\to\xi_l$
for almost every $x$. Since $G_j(x)\in\spn\{F_k(x)\colon k\}$, we get that
$\xi_l$ lies in the closed span of $\{F_k(x)\colon k\}$ for almost every
$x$. Discarding countably many null sets, this holds for all $l$
simultaneously.
\end{proof}

\subsection{Abelian projections in finite type I algebras}\label{ss:typeI}
Let $Q$ be a von Neumann algebra. The \emph{central support} of a projection
$f\in Q$ is the smallest projection $z$ in the center of $Q$ with
$f\leqslant z$. A projection $f\in Q$ is \emph{abelian} if $fQf$ is abelian.
The algebra $Q$ is \emph{of type I} if it contains an abelian projection with
central support $1$. Two projections $f,f'\in Q$ are \emph{equivalent} if
there is a partial isometry $w\in Q$ with $w^*w=f$ and $ww^*=f'$. We use two
facts.
\begin{enumerate}
\item[(T1)] Two abelian projections with the same central support are
equivalent \cite[Proposition 6.4.6]{KR}.
\item[(T2)] (Kadison \cite{K}) If $Q$ is a finite von Neumann algebra of
type I, then every masa of $Q$ contains an abelian projection of $Q$ with
central support $1$.
\end{enumerate}
We also recall how the central support is exhausted by subprojections.

\begin{lemma}\label{lem:central-support}
Let $q$ be a nonzero projection in a tracial von Neumann algebra $N$ and let
$z$ be its central support. Then there is a countable family of partial
isometries $w_i\in N$ such that
\[
w_i^*w_i\leqslant q,\qquad w_iw_i^*w_lw_l^*=0\quad(i\ne l),\qquad
\sum_iw_iw_i^*=z.
\]
\end{lemma}

\begin{proof}
Take a maximal family $(w_i)$ of partial isometries in $N$ with
$w_i^*w_i\leqslant q$ and pairwise orthogonal range projections
$w_iw_i^*\leqslant z$. It is countable since $\tau$ is faithful. Let
$e=z-\sum_iw_iw_i^*$. Recall that
$z=\bigvee_{u\in\cU(N)}uqu^*$: this supremum is invariant under conjugation
by unitaries of $N$, hence central, it dominates $q$, and every central
projection dominating $q$ dominates each $uqu^*$. If $e\ne 0$, then
$eNq\ne\{0\}$: otherwise $e\,uqu^*=0$ for all $u\in\cU(N)$, so $ez=0$,
contradicting $0\ne e\leqslant z$. Take
$y\in N$ with $eyq\ne 0$. The polar part $w$ of $eyq$ satisfies
$ww^*\leqslant e$ and $w^*w\leqslant q$, contradicting maximality. Hence
$e=0$.
\end{proof}

\subsection{Bernoulli shifts, cocycles and the regular representation}
\label{ss:bernoulli}
Let $\Gamma$ be a countable group and let $(K,m)$ be a standard probability
space. The \emph{Bernoulli shift} is the measure-preserving action of
$\Gamma$ on $(X,\mu)=(K^\Gamma,m^\Gamma)$ given by
\[
(gx)_h=x_{g^{-1}h}\qquad(g,h\in\Gamma,\ x\in X).
\]
We recall its properties. Assume that $\Gamma$ is infinite and that $m$ is
not a point mass.
\begin{enumerate}
\item[(B1)] The action is \emph{ergodic}: every $\Gamma$-invariant
measurable set has measure $0$ or $1$. Equivalently,
$L^\infty(X)^\Gamma=\IC 1$. (In fact the action is mixing.)
\item[(B2)] If $m$ has no atoms, the action is \emph{essentially free}:
for $g\ne e$, the equality $gx=x$ implies $x_{g^{-1}}=(gx)_e=x_e$, and
the coordinates at $g^{-1}\ne e$ and at $e$ are independent with law $m$,
so
\[
\mu(\{x\colon gx=x\})\leqslant\mu(\{x\colon x_{g^{-1}}=x_e\})=(m\times m)(\Delta)=0,
\]
where $\Delta\subseteq K\times K$ is the diagonal, which is a null set for
$m\times m$ by Fubini's theorem since $m$ has no atoms.
\item[(B3)] (\emph{Koopman representation.}) Let
$L^2_0(K)=L^2(K,m)\ominus\IC 1$. Then
\[
L^2(X)\ominus\IC 1=\bigoplus_{\emptyset\ne F\subseteq\Gamma\text{ finite}}
\ \bigotimes_{h\in F}L^2_0(K),
\]
and the unitary $\kappa_g\colon f\mapsto f\circ g^{-1}$ maps the summand of
$F$ onto the summand of $gF$.
\end{enumerate}
The \emph{left regular representation} of a group $H$ is the unitary
representation $\lambda_H$ on $\ell^2(H)$ given by
$\lambda_H(h)\delta_k=\delta_{hk}$. Suppose that a subgroup $H\subseteq\Gamma$
acts \emph{freely} on the set of nonempty finite subsets of $\Gamma$, that
is, $hF\ne F$ for $h\ne e$. Grouping the summands in (B3) along $H$-orbits,
we see that the restriction of $\kappa$ to $H$ on $L^2(X)\ominus\IC 1$ is a
direct sum of copies of $\lambda_H$. This is the case if $\Gamma$ is
torsion-free: if $hF=F$, then $h$ permutes the finite set $F$, so
$h^kf=f$ for some $k\geqslant 1$ and $f\in F$, hence $h^k=e$ and $h=e$.

\begin{theorem}[Kesten \cite{Ke}]\label{thm:kesten}
Let $H$ be the free group on two generators $a,b$ and let
$S=\{a,a^{-1},b,b^{-1}\}$. Then
$\big\|\sum_{h\in S}\lambda_H(h)\big\|=2\sqrt 3$.
\end{theorem}

Finally, let $G$ be a group of automorphisms of a von Neumann algebra and
let $\Gamma\curvearrowright(X,\mu)$ be a measure-preserving action. A
\emph{cocycle} is a measurable map $\theta\colon\Gamma\times X\to G$ such
that, for all $g,h\in\Gamma$ and almost every $x$,
\begin{equation}\label{eq:cocycle}
\theta(gh,x)=\theta(g,hx)\,\theta(h,x).
\end{equation}

\subsection{States on matrix algebras}\label{ss:states}
Let $S\cong M_k(\IC)$ be a matrix algebra with its non-normalized trace
$\Tr$. Every linear functional $\omega$ on $S$ has the form
$\omega(T)=\Tr(\rho T)$ for a unique $\rho\in S$, and
$\|\omega\|=\|\rho\|_1:=\Tr(|\rho|)$. The functional $\omega$ is a state if
and only if $\rho\geqslant 0$ and $\Tr(\rho)=1$; then $\rho$ is called the
\emph{density matrix} of $\omega$. We write $\|T\|_{HS}=\Tr(T^*T)^{1/2}$ for
the Hilbert--Schmidt norm on $S$.

\begin{lemma}[Powers--St{\o}rmer \cite{PS}]\label{lem:PS}
Let $\rho,\sigma\in S$ be density matrices. Then
\begin{equation}\label{eq:PS}
\|\sqrt\rho-\sqrt\sigma\|_{HS}^2\leqslant\|\rho-\sigma\|_1
\leqslant 2\|\sqrt\rho-\sqrt\sigma\|_{HS}.
\end{equation}
\end{lemma}

\section{The construction}\label{sec:construction}

\subsection{Weyl unitaries}\label{ss:weyl}
Let $V=(\mathbb{Z}/2\mathbb{Z})^3$ be the linear space over the field $\mathbb{Z}/2\mathbb{Z}$ and let $V^*$ be its dual space, so $|V|=|V^*|=8$. On the
standard basis $(\delta_t)_{t\in V}$ of $\ell^2(V)$, define
\[
X_v\delta_t=\delta_{t+v},\qquad
Z_\lambda\delta_t=(-1)^{\lambda(t)}\delta_t,\qquad
W_{v,\lambda}=X_vZ_\lambda\qquad(v\in V,\ \lambda\in V^*).
\]
Thus $X_v$ is the translation by $v$ and $Z_\lambda$ is the multiplication
by the character $t\mapsto(-1)^{\lambda(t)}$ of the group $V$. Both
$v\mapsto X_v$ and $\lambda\mapsto Z_\lambda$ are unitary representations,
and $X_v^2=Z_\lambda^2=1$.

\begin{lemma}\label{lem:weyl}
\begin{enumerate}
\item For $v,w\in V$ and $\lambda,\eta\in V^*$,
\begin{equation}\label{eq:weyl}
W_{v,\lambda}W_{w,\eta}=(-1)^{\lambda(w)}W_{v+w,\lambda+\eta}
=(-1)^{\lambda(w)+\eta(v)}W_{w,\eta}W_{v,\lambda}.
\end{equation}
In particular $W_{v,\lambda}^*=(-1)^{\lambda(v)}W_{v,\lambda}$.
\item The $64$ unitaries $W_{v,\lambda}$ form an orthonormal basis of
$M_8(\IC)=B(\ell^2(V))$ for the inner product $\ip{x}{y}=\tr(y^*x)$.
\item The algebras
\[
A_0=\{X_v\colon v\in V\}''=\spn\{X_v\colon v\in V\},\qquad
B_0=\{Z_\lambda\colon\lambda\in V^*\}''=\spn\{Z_\lambda\colon\lambda\in V^*\}
\]
are masas in $M_8(\IC)$; $B_0$ is the diagonal subalgebra. Moreover
\begin{equation}\label{eq:EWeyl}
E_{A_0}(W_{v,\lambda})=\begin{cases}W_{v,\lambda}&(\lambda=0)\\0&(\lambda\ne 0),\end{cases}
\qquad
E_{B_0}(W_{v,\lambda})=\begin{cases}W_{v,\lambda}&(v=0)\\0&(v\ne 0).\end{cases}
\end{equation}
In particular,
\begin{equation}\label{eq:orth}
E_{B_0}(X_v)=0\quad(v\ne 0),\qquad E_{A_0}(Z_\lambda)=0\quad(\lambda\ne 0).
\end{equation}
\item Every Weyl unitary normalizes $A_0$ and $B_0$.
\item There is a unitary $\Phi\in M_8(\IC)$ $($the Fourier transform of
$V)$ with $\Phi A_0\Phi^*=B_0$.
\end{enumerate}
\end{lemma}

\begin{proof}
(1) We have
\[
Z_\lambda X_w\delta_t=(-1)^{\lambda(t+w)}\delta_{t+w}
=(-1)^{\lambda(w)}X_wZ_\lambda\delta_t,
\]
so $Z_\lambda X_w=(-1)^{\lambda(w)}X_wZ_\lambda$. Hence
\[
W_{v,\lambda}W_{w,\eta}=X_vZ_\lambda X_wZ_\eta
=(-1)^{\lambda(w)}X_vX_wZ_\lambda Z_\eta=(-1)^{\lambda(w)}W_{v+w,\lambda+\eta}.
\]
Exchanging the roles gives
$W_{w,\eta}W_{v,\lambda}=(-1)^{\eta(v)}W_{v+w,\lambda+\eta}$, and the second
equality in \eqref{eq:weyl} follows. Taking $(w,\eta)=(v,\lambda)$ gives
$W_{v,\lambda}^2=(-1)^{\lambda(v)}$, hence
$W_{v,\lambda}^*=(-1)^{\lambda(v)}W_{v,\lambda}$.

(2) If $v\ne 0$, the matrix of $W_{v,\lambda}$ has zero diagonal, so
$\tr(W_{v,\lambda})=0$. If $v=0$ and $\lambda\ne 0$, then
$\tr(Z_\lambda)=\frac18\sum_{t\in V}(-1)^{\lambda(t)}=0$. By (1),
$W_{w,\eta}^*W_{v,\lambda}=\pm W_{v+w,\lambda+\eta}$, which has trace zero
unless $(v,\lambda)=(w,\eta)$. So the $64$ Weyl unitaries are orthonormal in
the $64$-dimensional space $M_8(\IC)$.

(3) The spans of $\{X_v\}$ and of $\{Z_\lambda\}$ are abelian unital
$*$-algebras of dimension $8$ by (2), hence masas (Example
\ref{ex:matrix}). The conditional expectation onto a subalgebra is the
orthogonal projection onto it; since $A_0$ is spanned by the basis vectors
$W_{v,0}$ and $B_0$ by the basis vectors $W_{0,\lambda}$,
\eqref{eq:EWeyl} follows from (2).

(4) By \eqref{eq:weyl}, $W_{v,\lambda}X_wW_{v,\lambda}^*=\pm X_w$ and
$W_{v,\lambda}Z_\eta W_{v,\lambda}^*=\pm Z_\eta$.

(5) For $\lambda\in V^*$ let $\chi_\lambda=8^{-1/2}\sum_t(-1)^{\lambda(t)}\delta_t$.
These are the joint eigenvectors of the $X_v$:
$X_v\chi_\lambda=(-1)^{\lambda(v)}\chi_\lambda$. They form an orthonormal
basis. Fix a linear isomorphism $\iota\colon V\to V^*$ and let
$\Phi\chi_{\iota(t)}=\delta_t$. Then $\Phi X_v\Phi^*$ is diagonal for every
$v$, so $\Phi A_0\Phi^*\subseteq B_0$, with equality by dimension.
\end{proof}

Let $R$, $\cA$ and $\cB$ be as in \eqref{eq:1.1}. More generally, for every
sequence $\varepsilon=(\varepsilon_i)_{i\geqslant 1}$ with
$\varepsilon_i\in\{A_0,B_0\}$, define
\[
P_\varepsilon=\bigot_{i\geqslant 1}\varepsilon_i\subseteq R.
\]
So $\cA=P_\varepsilon$ for the constant sequence $\varepsilon_i=A_0$ and
$\cB=P_\varepsilon$ for the constant sequence $\varepsilon_i=B_0$.

\begin{lemma}\label{lem:Peps}
Each $P_\varepsilon$ is a Cartan subalgebra of $R$.
\end{lemma}

\begin{proof}
It is a masa by Lemma \ref{lem:masa-product}. Let $w=w_1\otimes\cdots\otimes
w_m\otimes 1\otimes\cdots$ be a finite tensor of Weyl unitaries. By Lemma
\ref{lem:weyl}(4), $w$ normalizes the algebra generated by the elementary
tensors of $P_\varepsilon$, hence $w\in\cN_R(P_\varepsilon)$. By Lemma
\ref{lem:weyl}(2), these finite tensors span $\bigcup_mR_{[1,m]}$, which
generates $R$. Hence $\cN_R(P_\varepsilon)''=R$.
\end{proof}

\subsection{Symmetries of $R$}\label{ss:sym}
For $g\in\GL(V)$, let $P_g$ be the permutation unitary
$P_g\delta_t=\delta_{gt}$. Then
\begin{equation}\label{eq:Pg}
P_gW_{v,\lambda}P_g^*=W_{gv,\lambda\circ g^{-1}}.
\end{equation}
Indeed, $P_gX_vP_g^*\delta_t=P_gX_v\delta_{g^{-1}t}=\delta_{t+gv}$ and
$P_gZ_\lambda P_g^*\delta_t=(-1)^{\lambda(g^{-1}t)}\delta_t$. Consider the
finite group
\[
K_0=(V\oplus V^*)\rtimes\GL(V),\qquad g\cdot(v,\lambda)=(gv,\lambda\circ g^{-1}),
\]
with multiplication $(p,g)(q,h)=(p+g\cdot q,gh)$. For $p=(v,\lambda)$ write
$W_p=W_{v,\lambda}$.

\begin{lemma}\label{lem:K0}
The map $\beta^0\colon K_0\to\Aut(M_8(\IC))$,
$\beta^0_{(p,g)}=\Ad(W_pP_g)$, is a group homomorphism. Every
$\beta^0_{(p,g)}$ preserves $A_0$ and $B_0$, and
\begin{equation}\label{eq:beta0}
\beta^0_{(r,g)}(W_p)=(-1)^{[r,g\cdot p]_0}\,W_{g\cdot p},\qquad
[(v,\lambda),(w,\eta)]_0\overset{\triangle}{=}\lambda(w)+\eta(v)\in\mathbb{Z}/2\mathbb{Z}.
\end{equation}
\end{lemma}

\begin{proof}
By \eqref{eq:Pg} and \eqref{eq:weyl},
\[
W_pP_g\,W_qP_h=W_p(P_gW_qP_g^*)P_gP_h=W_pW_{g\cdot q}P_{gh}=\pm W_{p+g\cdot q}P_{gh}.
\]
Since $\Ad$ does not see the sign, $\beta^0$ is a homomorphism. By
\eqref{eq:Pg}, $\Ad P_g$ maps $X_v$ to $X_{gv}$ and $Z_\lambda$ to
$Z_{\lambda\circ g^{-1}}$, so it preserves $A_0$ and $B_0$; so does
$\Ad W_p$ by Lemma \ref{lem:weyl}(4). Finally, by \eqref{eq:Pg} and the
second equality of \eqref{eq:weyl},
$\beta^0_{(r,g)}(W_p)=W_rW_{g\cdot p}W_r^*=(-1)^{[r,g\cdot p]_0}W_{g\cdot p}$.
\end{proof}

Let $K=K_0^{\IN}$. It is a compact metrizable group; let $m_K$ be its Haar
probability measure, which is the product of the uniform measures on the
factors $K_0$. As a measure space,
\begin{equation}\label{eq:Kprod}
(K,m_K)=\big((V\oplus V^*)^{\IN},\text{Haar}\big)\times\big(\GL(V)^{\IN},m_G\big),
\qquad k=(r,g),
\end{equation}
where $G=\GL(V)^{\IN}$ and $m_G$ is its Haar measure. Let
\[
\beta\colon K\curvearrowright R,\qquad
\beta_k=\bigotimes_{i\geqslant 1}\beta^0_{k_i}
=\bigotimes_{i\geqslant 1}\Ad(W_{r_i}P_{g_i})\qquad(k=(r_i,g_i)_{i\geqslant 1})
\]
be the product action (Section \ref{ss:R}). It is an action by
trace-preserving automorphisms, and for every $y\in R$ the map
$k\mapsto\beta_k(y)$ is continuous for $\|\cdot\|_2$: this is clear for
$y\in R_{[1,m]}$, where $\beta_k(y)$ depends only on $k_1,\ldots,k_m$, and
the general case follows by approximation. We also consider the two
permutations of $\IN$
\[
\pi_0=(1\ 2)(3\ 4)(5\ 6)\cdots,\qquad \pi_1=(2\ 3)(4\ 5)(6\ 7)\cdots.
\]
We denote by the same symbols the automorphisms of $R$ that permute the
tensor positions. Since $\pi_j^2=\id$, the tensor factor at position $i$ of
$\pi_j(P_\varepsilon)$ is $\varepsilon_{\pi_j(i)}$. Together with Lemma
\ref{lem:K0} this gives
\begin{equation}\label{eq:preserve}
\beta_k(P_\varepsilon)=P_\varepsilon,\qquad
\pi_j(P_\varepsilon)=P_{\varepsilon\circ\pi_j}\qquad(k\in K,\ j=0,1).
\end{equation}
In particular, $\beta_k$ and $\pi_j$ preserve $\cA$ and $\cB$.

\begin{remark}\label{rem:roles}
The role of the two permutations is the following: every pair of
neighbours $\{i,i+1\}$ is exchanged by $\pi_0$ (if $i$ is odd) or by
$\pi_1$ (if $i$ is even). One permutation alone would not suffice: for
instance the sequence $\varepsilon=(A_0,A_0,B_0,B_0,A_0,A_0,\ldots)$ satisfies
$\varepsilon\circ\pi_0=\varepsilon$.
\end{remark}

\subsection{The action}\label{ss:action}
Let $\Gamma=\IF_5$ be the free group on the generators $a,b,c,s_0,s_1$ and let
$H=\langle a,b\rangle\cong\IF_2$. Let
\[
(X,\mu)=(K^\Gamma,m_K^{\Gamma}),\qquad (gx)_h=x_{g^{-1}h}\qquad(g,h\in\Gamma)
\]
be the Bernoulli shift with base $(K,m_K)$; see Section \ref{ss:bernoulli}.
Since $K$ is an infinite compact group, $m_K$ has no atoms. Write
$Z=L^\infty(X)$ and $N=Z\ot R=L^\infty(X,R)$. For $x\in X$, define
automorphisms of $R$ by
\begin{equation}\label{eq:theta}
\theta(a,x)=\theta(b,x)=\id_R,\qquad
\theta(c,x)=\beta_{x_e},\qquad
\theta(s_j,x)=\pi_j\quad(j=0,1),
\end{equation}
where $e$ is the identity of $\Gamma$ and $x_e\in K$ is the coordinate of
$x$ at $e$.

\begin{lemma}\label{lem:alpha}
\begin{enumerate}
\item For each generator $s\in\{a,b,c,s_0,s_1\}$, the formula
\[
(\alpha_sF)(x)=\theta(s,s^{-1}x)(F(s^{-1}x))\qquad(F\in N,\ x\in X)
\]
defines a trace-preserving automorphism $\alpha_s$ of $N$.
\item The map $s\mapsto\alpha_s$ extends uniquely to an action
$\alpha\colon\Gamma\to\Aut(N)$, and there is a unique cocycle
$\theta\colon\Gamma\times X\to\Aut(R)$ extending \eqref{eq:theta} such that
\begin{equation}\label{eq:alpha}
(\alpha_gF)(gx)=\theta(g,x)(F(x))\qquad(F\in N,\ g\in\Gamma,\ \aev x).
\end{equation}
\item Every $\theta(g,x)$ is a finite product of automorphisms of the form
$\beta_k^{\pm 1}$ $(k\in K)$ and $\pi_0,\pi_1$. Consequently
\begin{equation}\label{eq:theta-preserve}
\theta(g,x)(\cA)=\cA,\qquad\theta(g,x)(\cB)=\cB\qquad(g\in\Gamma,\ x\in X).
\end{equation}
Moreover $\theta(h,x)=\id_R$ for all $h\in H$.
\item The restriction of $\alpha$ to $Z=L^\infty(X)$ is the Bernoulli
shift: $\alpha_g(f)=f\circ g^{-1}$ for $f\in Z$.
\end{enumerate}
\end{lemma}

\begin{proof}
(1) The map $x\mapsto\theta(s,x)$ is constant for $s\ne c$, and for $s=c$
the function $x\mapsto\theta(c,x)(y)=\beta_{x_e}(y)$ is $\|\cdot\|_2$-continuous
in $x_e$ for every $y\in R$. Hence $x\mapsto\theta(s,s^{-1}x)(F(s^{-1}x))$ is
a bounded measurable $R$-valued function for $F\in N$, so $\alpha_sF\in N$.
The map $\alpha_s$ is a $*$-homomorphism because each $\theta(s,x)$ is one.
It is bijective with inverse $(\alpha_s^{-1}F)(x)=\theta(s,x)^{-1}(F(sx))$.
It preserves the trace because $\theta(s,x)$ preserves $\tau$ and $s$
preserves $\mu$:
\[
\tau_N(\alpha_sF)=\int_X\tau\big(\theta(s,x)(F(x))\big)\,d\mu(x)
=\int_X\tau(F(x))\,d\mu(x)=\tau_N(F).
\]

(2) Since $\Gamma$ is free on $a,b,c,s_0,s_1$, the assignment
$s\mapsto\alpha_s$ extends uniquely to a homomorphism
$\alpha\colon\Gamma\to\Aut(N)$. Define $\theta(g,x)$ by induction on the
word length of $g$: put $\theta(e,x)=\id$,
\[
\theta(s^{-1},x)=\theta(s,s^{-1}x)^{-1},\qquad
\theta(tg,x)=\theta(t,gx)\,\theta(g,x)
\]
for generators $s$ and for $t\in\{a^{\pm1},b^{\pm1},c^{\pm 1},s_0^{\pm1},
s_1^{\pm 1}\}$ such that $tg$ is a reduced word. Then \eqref{eq:alpha}
holds for $g=s^{-1}$ by the formula for $\alpha_s^{-1}$ in (1), and if
\eqref{eq:alpha} holds for $t$ and for $g$, then
\[
(\alpha_{tg}F)(tgx)=(\alpha_t(\alpha_gF))(t\cdot gx)
=\theta(t,gx)\big((\alpha_gF)(gx)\big)=\theta(t,gx)\theta(g,x)(F(x)).
\]
So \eqref{eq:alpha} holds for all $g$. The same computation with arbitrary
$g,h\in\Gamma$ shows that
$\theta(gh,x)(F(x))=\theta(g,hx)\theta(h,x)(F(x))$ for all $F\in N$ and
almost every $x$; applying this to the constant functions $F=1\otimes y$
with $y$ in a countable dense subset of $R$ gives the cocycle identity
\eqref{eq:cocycle}. Uniqueness is clear, since \eqref{eq:alpha} determines
$\theta(g,x)$ almost everywhere.

(3) By the inductive definition, $\theta(g,x)$ is a product of
automorphisms $\theta(s,y)^{\pm 1}$ with $s$ a generator and $y\in X$, that
is, of automorphisms $\id$, $\beta_k^{\pm 1}$ and $\pi_j^{\pm 1}=\pi_j$. By
\eqref{eq:preserve} they all preserve $\cA$ and $\cB$. If $h\in H$, only
the generators $a,b$ occur, so $\theta(h,x)=\id_R$.

(4) For $f\in Z$ we have $f(x)\in\IC 1$, which is fixed by $\theta(g,x)$.
So \eqref{eq:alpha} gives $(\alpha_gf)(gx)=f(x)$.
\end{proof}

Let $M$, $A$ and $B$ be as in \eqref{eq:1.2}, and let $(U_g)_{g\in\Gamma}$ be
the canonical unitaries in $M=N\rtimes_\alpha\Gamma$; see Section
\ref{ss:crossed}.

\begin{lemma}\label{lem:factor}
The following hold.
\begin{enumerate}
\item $Z'\cap M=N$.
\item $M$ is a type $\II$ factor with separable predual.
\item $A$ and $B$ are Cartan subalgebras of $M$.
\end{enumerate}
\end{lemma}

\begin{proof}
(1) Since $Z$ is the center of $N$, we have $N\subseteq Z'\cap M$.
Conversely, let $y\in Z'\cap M$ with Fourier coefficients $y_g=E_N(yU_g^*)$.
For $z\in Z$, comparing the Fourier coefficients of $zy=yz$ by means of
\eqref{eq:fourier-mult} gives
\[
z\,y_g=y_g\,\alpha_g(z)=\alpha_g(z)\,y_g,\qquad\text{that is,}\qquad
(z-\alpha_g(z))\,y_g=0\qquad(z\in Z,\ g\in\Gamma).
\]
Fix $g\ne e$. By (B2) the Bernoulli shift is essentially free, so
$gx\ne x$ for almost every $x$. As in Step 1 of the proof of Lemma
\ref{lem:dye}, there is a partition $X=\bigsqcup_{k\geqslant 1}Y_k$ up to a
null set with $gY_k\cap Y_k=\emptyset$. Take $z=1_{Y_k}$. By Lemma
\ref{lem:alpha}(4), $\alpha_g(1_{Y_k})=1_{gY_k}$. Multiplying
$(1_{Y_k}-1_{gY_k})y_g=0$ by $1_{Y_k}$ gives $1_{Y_k}y_g=0$. Summing over
$k$, we get $y_g=0$ for all $g\ne e$. Hence $y=y_e\in N$.

(2) Let $y$ be in the center of $M$. By (1), $y\in N$, and $y$ commutes
with $N$, so $y\in Z$. Moreover $\alpha_g(y)=U_gyU_g^*=y$ for all $g$. By
ergodicity (B1), $y\in\IC 1$. So $M$ is a factor. It has the faithful normal
tracial state of Section \ref{ss:crossed}, and it is infinite-dimensional
since it contains $R$. Hence $M$ is a type $\II$ factor. Its predual is
separable since $L^2(M)=L^2(X)\otimes L^2(R)\otimes\ell^2(\Gamma)$ is
separable.

(3) By Lemma \ref{lem:Peps}, $\cA$ is a masa in $R$, so $A=Z\ot\cA$ is a
masa in $N$ by Proposition \ref{prop:fields}(6). If $y\in A'\cap M$, then
$y\in Z'\cap M=N$ by (1), so $y\in A'\cap N=A$. Thus $A$ is a masa in $M$.

We next show that $\cN_M(A)''=M$. First, let $F\in A$. By Proposition
\ref{prop:fields}, $F(x)\in\cA$ for almost every $x$. By \eqref{eq:alpha}
and \eqref{eq:theta-preserve},
\[
(U_gFU_g^*)(gx)=\alpha_g(F)(gx)=\theta(g,x)(F(x))\in\cA.
\]
Hence $U_gAU_g^*\subseteq A$ for all $g$; applying this to $g^{-1}$ gives
equality. So $U_g\in\cN_M(A)$. Second, $\cU(Z)\subseteq\cU(A)\subseteq\cN_M(A)$,
and for every finite tensor $w$ of Weyl unitaries, $1\otimes w$ normalizes
$A=Z\ot\cA$ by the proof of Lemma \ref{lem:Peps}. These unitaries generate
$Z\ot R=N$. Hence $\cN_M(A)''$ contains $N$ and all $U_g$, so it equals $M$.
The same proof applies to $B$.
\end{proof}

\section{Reduction to the fibers}\label{sec:reduction}

In this section, we move an arbitrary Cartan subalgebra of $M$ into $N$ and
we study its fibers. We adapt the approach of \cite[Lemmas 2.3 and 2.4]{S}.
We start with the dichotomy of Popa and Vaes.

\begin{lemma}\label{lem:PV}
Let $D$ be a Cartan subalgebra of $M$. Then $Dp\prec_MqNq$ for all nonzero
projections $p\in D$ and $q\in N$.
\end{lemma}

\begin{proof}
The proof has three steps.

\emph{Step 1: $D\prec_MN$.} The algebra $D$ is abelian, hence amenable,
hence amenable relative to $N$, and $\cN_M(D)''=M$. By Theorem \ref{thm:PV},
either $D\prec_MN$ or $M$ is amenable relative to $N$. We show that the
second case is impossible. Suppose that there is a state $\varphi$ on
$\langle M,e_N\rangle$ with $\varphi(yT)=\varphi(Ty)$ for $y\in M$ and
$T\in\langle M,e_N\rangle$. For $g\in\Gamma$, the operator
$e_g=U_ge_NU_g^*\in\langle M,e_N\rangle$ is the projection of $L^2(M)$ onto
$U_gL^2(N)=L^2(N)U_g$. By Section \ref{ss:crossed}, these projections are
pairwise orthogonal and $\sum_ge_g=1$. Hence
\[
\iota\colon\ell^\infty(\Gamma)\to\langle M,e_N\rangle,\qquad
\iota(F)=\sum_{g\in\Gamma}F(g)\,e_g
\]
is a unital $*$-homomorphism, and
$U_h\iota(F)U_h^*=\sum_gF(g)e_{hg}=\iota(F(h^{-1}\,\cdot\,))$. Therefore
$\mathfrak m(F)=\varphi(\iota(F))$ is a state on $\ell^\infty(\Gamma)$ with
\[
\mathfrak m(F(h^{-1}\,\cdot\,))=\varphi(U_h\iota(F)U_h^*)=\varphi(\iota(F))
=\mathfrak m(F)\qquad(h\in\Gamma).
\]
So $\mathfrak m$ is a left invariant mean on $\Gamma$. This is impossible
since the free group $\Gamma=\IF_5$ is not amenable. Hence $D\prec_MN$.

\emph{Step 2: $Dp\prec_MN$ for every nonzero projection $p\in D$.} Since
$D\prec_MN$ and $D$ is a masa in $M$, Remark \ref{rem:normalize} gives a
nonzero projection $p_0\in D$, a $*$-homomorphism $\psi\colon Dp_0\to N$
and a partial isometry $v\in M$ with
\[
v^*v=p_0,\qquad vd=\psi(d)v\quad(d\in Dp_0).
\]
The projection $\bigvee_{w\in\cN_M(D)}w^*p_0w$ is nonzero and commutes with
$\cN_M(D)$, hence with $\cN_M(D)''=M$. Since $M$ is a factor, it equals $1$.
Therefore there is $w\in\cN_M(D)$ with $p\cdot w^*p_0w\ne 0$. Both $p$ and
$w^*p_0w$ are projections in the abelian algebra $D$, so
\[
p_2=p\,w^*p_0w
\]
is a nonzero projection in $D$ with $p_2\leqslant p$ and
$wp_2w^*\leqslant p_0$. For $d\in Dp_2$ we have $wdw^*\in Dp_0$, and so
\[
(vwp_2)\,d=v\,(wdw^*)\,wp_2=\psi(wdw^*)\,(vwp_2)\qquad(d\in Dp_2).
\]
Moreover $(vwp_2)^*(vwp_2)=p_2w^*p_0wp_2=p_2$, so $vwp_2$ is a nonzero
partial isometry. Since $d\mapsto\psi(wdw^*)$ is a $*$-homomorphism
$Dp_2\to N$, we get $Dp_2\prec_MN$, and hence $Dp\prec_MN$ by Remark
\ref{rem:normalize}(4).

\emph{Step 3: $Dp\prec_MqNq$.} Suppose that $Dp\nprec_MqNq$. By Theorem
\ref{thm:popa} and \eqref{eq:corner-exp}, there are $u_j\in\cU(Dp)$ such
that
\begin{equation}\label{eq:step3a}
\|q\,E_N(xu_jy)\,q\|_2\longrightarrow 0\qquad(x,y\in M).
\end{equation}
(Apply \eqref{eq:popa} to $qxp$ and $pyq$ and note that $u_j=pu_jp$.) Fix
$x,y\in M$ and put $T_j=E_N(xu_jy)\in N$; then
$\sup_j\|T_j\|\leqslant\|x\|\|y\|$. Let $r,s\in N$ and $g\in\Gamma$. By
\eqref{eq:EN-equiv},
\[
E_N\big((rU_gx)\,u_j\,(yU_g^*s)\big)=r\,E_N\big(U_g(xu_jy)U_g^*\big)\,s
=r\,\alpha_g(T_j)\,s.
\]
Applying \eqref{eq:step3a} to $rU_gx$ and $yU_g^*s$ in place of $x$ and
$y$, we get
\begin{equation}\label{eq:step3b}
\|q\,r\,\alpha_g(T_j)\,s\,q\|_2\longrightarrow 0\qquad(r,s\in N,\ g\in\Gamma).
\end{equation}
Let $z\in Z$ be the central support of $q$ in $N$, and let $(w_i)$ be as in
Lemma \ref{lem:central-support}, so that $z=\sum_iw_iw_i^*$ and
$w_i=w_iq$. Fix $g$ and write $T_j'=\alpha_g(T_j)$. Since $z$ is central in
$N$ and the projections $w_iw_i^*$ are pairwise orthogonal,
\[
\|zT_j'\|_2^2=\|zT_j'z\|_2^2=\sum_{i,l}\|w_iw_i^*T_j'w_lw_l^*\|_2^2,
\qquad
\|w_iw_i^*T_j'w_lw_l^*\|_2\leqslant\|q\,w_i^*\,T_j'\,w_l\,q\|_2,
\]
where the last inequality uses \eqref{eq:2norm} and $w_i^*=qw_i^*$,
$w_l=w_lq$. By \eqref{eq:step3b} with $r=w_i^*$ and $s=w_l$, each term
tends to $0$ as $j\to\infty$. Given $\delta>0$, choose $I$ with
$\tau(z-z_I)<\delta$, where $z_I=\sum_{i\leqslant I}w_iw_i^*$. Then
\[
\|zT_j'z\|_2^2\leqslant\|z_IT_j'z_I\|_2^2+\|(z-z_I)T_j'\|_2^2+\|T_j'(z-z_I)\|_2^2
\leqslant\sum_{i,l\leqslant I}\|w_iw_i^*T_j'w_lw_l^*\|_2^2
+2\|x\|^2\|y\|^2\delta.
\]
Letting $j\to\infty$ and then $\delta\to 0$, we get
$\|z\alpha_g(T_j)\|_2\to 0$. Since $\alpha_g$ preserves the trace,
\begin{equation}\label{eq:step3c}
\|\alpha_{g^{-1}}(z)\,T_j\|_2=\|z\,\alpha_g(T_j)\|_2\longrightarrow 0\qquad(g\in\Gamma).
\end{equation}
The projection $\bigvee_{g\in\Gamma}\alpha_{g^{-1}}(z)\in Z$ is nonzero and
$\Gamma$-invariant. By ergodicity (B1), it equals $1$. Given $\delta>0$,
choose a finite set $\Lambda\subseteq\Gamma$ such that
$z_\Lambda=\bigvee_{g\in\Lambda}\alpha_{g^{-1}}(z)$ satisfies
$\tau(1-z_\Lambda)<\delta$. Since the projections $\alpha_{g^{-1}}(z)$
commute, $z_\Lambda\leqslant\sum_{g\in\Lambda}\alpha_{g^{-1}}(z)$, and so
\[
\|T_j\|_2^2=\|z_\Lambda T_j\|_2^2+\|(1-z_\Lambda)T_j\|_2^2
\leqslant\sum_{g\in\Lambda}\|\alpha_{g^{-1}}(z)T_j\|_2^2+\|x\|^2\|y\|^2\delta.
\]
By \eqref{eq:step3c}, $\limsup_j\|T_j\|_2^2\leqslant\|x\|^2\|y\|^2\delta$ for
every $\delta>0$. Hence
\[
\|E_N(xu_jy)\|_2\longrightarrow 0\qquad(x,y\in M).
\]
By Theorem \ref{thm:popa}, this means $Dp\nprec_MN$, which contradicts
Step 2.
\end{proof}

We next move the range projection of the intertwiner into $N$.

\begin{lemma}\label{lem:range}
Let $D$ be a Cartan subalgebra of $M$. For all nonzero projections $p\in D$
and $q\in N$, there is a nonzero partial isometry $v\in M$ such that
\begin{equation}\label{eq:step3}
v^*v\in Dp,\qquad vv^*\in qNq,\qquad vDv^*\subseteq N.
\end{equation}
\end{lemma}

\begin{proof}
By Lemma \ref{lem:PV} and Remark \ref{rem:normalize}, there are nonzero
projections $p_1\in Dp$, $q_0\in qNq$, a unital $*$-homomorphism
$\psi\colon Dp_1\to q_0Nq_0$ and a partial isometry $v_0\in q_0Mp_1$ with
\[
v_0^*v_0=p_1,\qquad v_0d=\psi(d)v_0,\qquad dv_0^*=v_0^*\psi(d)\qquad(d\in Dp_1).
\]
Let
\[
Q=\psi(Dp_1)'\cap q_0Mq_0,\qquad f=v_0v_0^*.
\]
By Remark \ref{rem:normalize}(1), $f\in Q$.

\emph{Step 1: $f$ is an abelian projection of $Q$.} Let $y\in Q$ and
$d\in Dp_1$. Then
\[
(v_0^*yv_0)\,d=v_0^*y\psi(d)v_0=v_0^*\psi(d)yv_0=d\,(v_0^*yv_0).
\]
Hence $v_0^*Qv_0\subseteq(Dp_1)'\cap p_1Mp_1=Dp_1$, because $D$ is a masa in
$M$. It follows that
\[
fQf=v_0(v_0^*Qv_0)v_0^*\subseteq v_0Dp_1v_0^*=\psi(Dp_1)f,
\]
which is abelian. Thus $f$ is an abelian projection in $Q$.

\emph{Step 2: replacing $f$ by a projection in $N$.} Let $z$ be the central
support of $f$ in $Q$. Then $Qz$ contains the abelian projection $f$ with
central support $z$, so $Qz$ is of type I; it is finite since $M$ is finite.
Since $Z$ is the center of $N$ and $\psi(Dp_1)\subseteq q_0Nq_0$, we have
$Zq_0\subseteq Q$. Hence $Zq_0z$ is an abelian subalgebra of $Qz$. By Zorn's
lemma, there is a masa $\fA$ of $Qz$ with $Zq_0z\subseteq\fA$. By (T2),
$\fA$ contains an abelian projection $f'$ of $Qz$ with central support $z$.
By (T1), $f$ and $f'$ are equivalent in $Q$: there is a partial isometry
$w\in Q$ with $w^*w=f$ and $ww^*=f'$. Let
\[
v=wv_0.
\]
Then $v^*v=v_0^*fv_0=p_1$, and since $w\in Q$ commutes with $\psi(Dp_1)$,
\[
vd=wv_0d=w\psi(d)v_0=\psi(d)wv_0=\psi(d)v\qquad(d\in Dp_1).
\]
Moreover $vv^*=wfw^*=f'$.

\emph{Step 3: $f'\in q_0Nq_0$.} Let $\zeta\in Z$. Since $f'\in\fA$,
$f'\leqslant z$ and $\zeta q_0z\in\fA$, we get
\[
\zeta q_0\,f'=\zeta q_0z\,f'=f'\,\zeta q_0z=f'\,\zeta q_0.
\]
As $f'\in q_0Mq_0$ and $q_0\in N$ commutes with $\zeta$, this gives
$\zeta f'=f'\zeta$. So $f'\in Z'\cap M=N$ by Lemma \ref{lem:factor}(1), and
$f'\in q_0Nq_0\subseteq qNq$.

\emph{Step 4: conclusion.} For $d\in D$ we have $vd=vp_1d=v(dp_1)$, hence
\[
vdv^*=\psi(dp_1)\,vv^*=\psi(dp_1)\,f'\in N.
\]
Together with $v^*v=p_1\in Dp$ and $vv^*=f'\in qNq$, this proves
\eqref{eq:step3}.
\end{proof}

\begin{proposition}\label{prop:intoN}
Let $D$ be a Cartan subalgebra of $M$. Then there is a unitary $u\in M$ such
that $uDu^*\subseteq N$.
\end{proposition}

\begin{proof}
By Zorn's lemma, take a maximal family $(v_i)_{i\in I}$ of nonzero partial
isometries in $M$ such that $v_iDv_i^*\subseteq N$, the initial projections
$p_i=v_i^*v_i$ lie in $D$ and are pairwise orthogonal, and the final
projections $q_i=v_iv_i^*$ lie in $N$ and are pairwise orthogonal. The
family is countable. Since $\tau(p_i)=\tau(q_i)$,
\[
\tau\Big(1-\sum_ip_i\Big)=\tau\Big(1-\sum_iq_i\Big).
\]
If this number were positive, then $p=1-\sum_ip_i\in D$ and
$q=1-\sum_iq_i\in N$ would be nonzero projections, and Lemma
\ref{lem:range} would give a nonzero partial isometry $v$ with
$v^*v\in Dp$, $vv^*\in qNq$ and $vDv^*\subseteq N$, contradicting
maximality. Hence $\sum_ip_i=\sum_iq_i=1$, and $u=\sum_iv_i$ (strongly
convergent) is a unitary. For $d\in D$ and $i\ne j$, we have
$v_idv_j^*=v_ip_idp_jv_j^*=v_idp_ip_jv_j^*=0$. It follows that
\[
udu^*=\sum_iv_idv_i^*\in N.\qedhere
\]
\end{proof}

Let $D\subseteq N$ be a Cartan subalgebra of $M$. Since $Z$ commutes with
$N\supseteq D$ and $D$ is a masa in $M$, we have $Z\subseteq D'\cap M=D$.
Clearly $D$ is a masa in $N$. By Proposition \ref{prop:fields}, we can write
\[
D=\int_X^\oplus D_x\,d\mu(x),
\]
where $D_x$ is a masa in $R$ for almost every $x$. The next lemma compares
the fibers of two such algebras. Recall that every $F\in N$ is a function
on $X$ with values in $R$.

\begin{lemma}\label{lem:coef}
Let $D_1,D_2\subseteq N$ be masas of $M$ and let $w\in\cU(M)$ with
$wD_1w^*=D_2$. Fix $g\in\Gamma$ and let $b=E_N(wU_g^*)\in N$. Then for almost
every $x\in X$ with $b(gx)\ne 0$, the polar part $v$ of $b(gx)$ satisfies
\begin{equation}\label{eq:polar}
v^*v\in\theta(g,x)(D_{1,x}),\qquad vv^*\in D_{2,gx},\qquad
v\,\theta(g,x)(D_{1,x})\,v^*=D_{2,gx}\,vv^*,
\end{equation}
and moreover $|b(gx)|\in\theta(g,x)(D_{1,x})$.
\end{lemma}

\begin{proof}
As explained above, $Z\subseteq D_1\cap D_2$ and $D_1,D_2$ are masas of
$N$, so their fibers $D_{1,x}$ and $D_{2,x}$ are masas of $R$ for almost
every $x$.

\emph{Step 1: an intertwining relation in $N$.} For $d\in D_1$, we have
\[
wdU_g^*=wU_g^*(U_gdU_g^*)=wU_g^*\,\alpha_g(d)\qquad\text{and}\qquad
wdU_g^*=(wdw^*)\,wU_g^*.
\]
Since $\alpha_g(d)\in N$ and $wdw^*\in D_2\subseteq N$, applying $E_N$ and
using (E1) gives
\begin{equation}\label{eq:coef}
b\,\alpha_g(d)=(wdw^*)\,b\qquad(d\in D_1).
\end{equation}

\emph{Step 2: passing to the fibers.} Let $(d_n)_{n\geqslant 1}$ be a
sequence of unitaries generating $D_1$. Then $(wd_nw^*)_n$ is a sequence
of unitaries generating $D_2$. By Proposition \ref{prop:fields}(1), for
almost every $x$ the unitaries $d_n(x)$ generate $D_{1,x}$, and for almost
every $y$ the unitaries $(wd_nw^*)(y)$ generate $D_{2,y}$. Since $g$
preserves $\mu$, the following holds for almost every $x$: the unitaries
\[
a_n:=\alpha_g(d_n)(gx)=\theta(g,x)(d_n(x))\qquad\text{generate}\qquad
\fA_1:=\theta(g,x)(D_{1,x}),
\]
the unitaries
\[
c_n:=(wd_nw^*)(gx)\qquad\text{generate}\qquad\fA_2:=D_{2,gx},
\]
both $\fA_1$ and $\fA_2$ are masas of $R$, and, evaluating \eqref{eq:coef}
at the point $gx$,
\begin{equation}\label{eq:Tac}
T\,a_n=c_n\,T\qquad(n\geqslant 1),\qquad\text{where }T:=b(gx)\in R.
\end{equation}
Fix such an $x$ with $T\ne 0$.

\emph{Step 3: the polar decomposition.} From \eqref{eq:Tac} we get
$c_n^*T=Ta_n^*$, and hence
\begin{align*}
T^*T\,a_n&=T^*c_nT=(c_n^*T)^*T=(Ta_n^*)^*T=a_n\,T^*T,\\
TT^*\,c_n&=T(c_n^*T)^*=T(Ta_n^*)^*=Ta_nT^*=c_n\,TT^*.
\end{align*}
Thus $T^*T$ commutes with the generators of the masa $\fA_1$, so
$T^*T\in\fA_1$ and $|T|=(T^*T)^{1/2}\in\fA_1$. Similarly $TT^*\in\fA_2$. Let
$T=v|T|$ be the polar decomposition. Then $v^*v$ is the support projection
of $|T|$, so $v^*v\in\fA_1$, and $vv^*$ is the support projection of $TT^*$,
so $vv^*\in\fA_2$. Since $a_n$ commutes with $|T|$, \eqref{eq:Tac} gives
\[
(va_n-c_nv)\,|T|=v|T|a_n-c_nv|T|=Ta_n-c_nT=0.
\]
Hence $(va_n-c_nv)v^*v=0$. As $a_n$ commutes with $v^*v$, this means
\begin{equation}\label{eq:vac}
v\,a_n=c_n\,v\qquad(n\geqslant 1).
\end{equation}

\emph{Step 4: conclusion.} Since $v^*v\in\fA_1$ and $\fA_1$ is abelian, the
map $\Psi\colon\fA_1\to vv^*Rvv^*$, $\Psi(a)=vav^*$, is a normal unital
$*$-homomorphism. By \eqref{eq:vac}, $\Psi(a_n)=c_nvv^*$. The image of a von
Neumann algebra under a normal $*$-homomorphism is the von Neumann algebra
generated by the images of generators. Since the $a_n$ generate $\fA_1$ and
the $c_n$ generate $\fA_2$, we get $v\fA_1v^*=\fA_2vv^*$. This proves
\eqref{eq:polar}.
\end{proof}

\begin{lemma}\label{lem:fiber}
Let $D\subseteq N$ be a Cartan subalgebra of $M$. Then $D_x$ is a Cartan
subalgebra of $R$ for almost every $x\in X$. Moreover, for every $g\in\Gamma$,
\begin{equation}\label{eq:fiber}
D_{gx}\uc\theta(g,x)(D_x)\quad\text{in }R\qquad(\aev x\in X).
\end{equation}
\end{lemma}

\begin{proof}
\emph{Step 1: a dense family of coefficients.} The linear span of
$\cN_M(D)$ is a unital $*$-algebra generating $M$, hence it is dense in
$L^2(M)$ by (F2). Since $L^2(M)$ is separable, we can choose a countable set
$\cW\subseteq\cN_M(D)$ whose linear span is dense in $L^2(M)$. For
$w\in\cW$ and $g\in\Gamma$, let
\[
b_{w,g}=E_N(wU_g^*)\in N.
\]
For fixed $g$, the map $y\mapsto E_N(yU_g^*)$ extends to a bounded linear
map $L^2(M)\to L^2(N)$, which is surjective because it maps $yU_g$ to $y$
for $y\in N$. A bounded surjection maps dense subspaces onto dense
subspaces. Hence the elements $b_{w,g}$, $w\in\cW$, span a dense subspace of
$L^2(N)=L^2(X,L^2(R))$. By Lemma \ref{lem:fiber-dense}, and since $g$
preserves $\mu$,
\begin{equation}\label{eq:dense}
\overline{\spn}\{b_{w,g}(gx)\colon w\in\cW\}=L^2(R)
\qquad(g\in\Gamma,\ \aev x\in X).
\end{equation}

\emph{Step 2: the fibers are Cartan.} Take $g=e$, so $\theta(e,x)=\id$. Let
$w\in\cW$ and apply Lemma \ref{lem:coef} with $D_1=D_2=D$. For almost every
$x$ with $b_{w,e}(x)\ne 0$, the polar part $v$ of $b_{w,e}(x)$ satisfies
$v^*v\in D_x$, $vv^*\in D_x$ and $vD_xv^*=D_xvv^*$, that is, $v$ is a partial
normalizer of the masa $D_x$, and $|b_{w,e}(x)|\in D_x$. By Lemma
\ref{lem:dye},
\[
b_{w,e}(x)=v\,|b_{w,e}(x)|\in\cN_R(D_x)''.
\]
Since $\cW$ is countable, this holds for all $w\in\cW$ and almost every
$x$. By \eqref{eq:dense}, the von Neumann algebra $\cN_R(D_x)''$ is dense in
$L^2(R)$, so $\cN_R(D_x)''=R$ by Lemma \ref{lem:dense}. Hence $D_x$ is a
Cartan subalgebra of $R$ for almost every $x$.

\emph{Step 3: equivariance.} Now let $g\in\Gamma$ be arbitrary. By Step 2
and since $g$ preserves $\mu$, for almost every $x$ both $D_{gx}$ and
$\theta(g,x)(D_x)$ are Cartan subalgebras of $R$. By \eqref{eq:dense}, for
almost every $x$ there is $w\in\cW$ with $b_{w,g}(gx)\ne 0$. By Lemma
\ref{lem:coef} with $D_1=D_2=D$, the polar part $v$ of $b_{w,g}(gx)$ is a
nonzero partial isometry satisfying \eqref{eq:polar}. Lemma
\ref{lem:corner}, applied to $P=\theta(g,x)(D_x)$ and $Q=D_{gx}$, gives
\eqref{eq:fiber}.
\end{proof}

\begin{corollary}\label{cor:converse}
Let $D_1,D_2\subseteq N$ be Cartan subalgebras of $M$ with $D_1\uc D_2$ in
$M$. Then there are $g\in\Gamma$ and a measurable set $Y\subseteq X$ with
$\mu(Y)>0$ such that
\[
D_{2,gx}\uc\theta(g,x)(D_{1,x})\quad\text{in }R\qquad(x\in Y).
\]
\end{corollary}

\begin{proof}
Let $w\in\cU(M)$ with $wD_1w^*=D_2$. Since $w\ne 0$, there is $g\in\Gamma$
such that the Fourier coefficient $b=E_N(wU_g^*)$ is nonzero. Then
$Y_0=\{x\colon b(gx)\ne 0\}$ has positive measure. By Lemma
\ref{lem:fiber}, $D_{2,gx}$ and $\theta(g,x)(D_{1,x})$ are Cartan
subalgebras of $R$ for almost every $x$. By Lemma \ref{lem:coef}, for almost
every $x\in Y_0$ the polar part of $b(gx)$ satisfies \eqref{eq:polar}. By
Lemma \ref{lem:corner}, $D_{2,gx}\uc\theta(g,x)(D_{1,x})$ for almost every
$x\in Y_0$. Remove a null set from $Y_0$ to get $Y$.
\end{proof}

\section{Unitary conjugacy on finite intervals}\label{sec:intervals}

We work in $R=\bigot_{i\geqslant 1}M_8(\IC)$ and use the notation
$R_{[n,m]}$, $R_{\geqslant n}$ of Section \ref{ss:R}. The goal of this
section is to attach to two Cartan subalgebras $C,F\subseteq R$ numbers
$d_n(C,F)$ which only depend on the restrictions of $E_C$ and $E_F$ to the
tensor positions $\geqslant n$, and which decide whether $C\uc F$.

\subsection{The states $\omega_C$}
Let $R^{\op}$ be the opposite algebra of $R$: it has the same underlying
vector space and involution, with elements written $b^{\op}$ and product
$a^{\op}b^{\op}=(ba)^{\op}$; so $(b^{\op})^*=(b^*)^{\op}$. Let
$R\odot R^{\op}$ be the algebraic tensor product, which is a unital
$*$-algebra. For a Cartan subalgebra $C\subseteq R$ (more generally for any
von Neumann subalgebra), define a linear functional $\omega_C$ on
$R\odot R^{\op}$ by
\begin{equation}\label{eq:omega}
\omega_C(a\otimes b^{\op})=\tau(E_C(a)b),\qquad\text{so that}\qquad
\omega_C(a\otimes(a^*)^{\op})=\tau(E_C(a)a^*)=\|E_C(a)\|_2^2.
\end{equation}
For a unitary $u\in R$ put
\[
t_u=u\otimes(u^*)^{\op}\in R\odot R^{\op}.
\]
It is a unitary of $R\odot R^{\op}$, and
$t_u^*(a\otimes b^{\op})t_u=u^*au\otimes(u^*bu)^{\op}$, because
$u^{\op}b^{\op}(u^*)^{\op}=(u^*bu)^{\op}$.

\begin{lemma}\label{lem:omega}
Let $C\subseteq R$ be a von Neumann subalgebra and write
$\|Y\|_\omega=\omega_C(Y^*Y)^{1/2}$ for $Y\in R\odot R^{\op}$.
\begin{enumerate}
\item $\omega_C(1)=1$ and $\omega_C(Y^*Y)\geqslant 0$ for all
$Y\in R\odot R^{\op}$. Hence $\|\cdot\|_\omega$ is a seminorm and
\begin{equation}\label{eq:CS}
|\omega_C(Y_1^*Y_2)|\leqslant\|Y_1\|_\omega\,\|Y_2\|_\omega
\qquad(Y_1,Y_2\in R\odot R^{\op}).
\end{equation}
\item $\|a\otimes 1\|_\omega=\|a\|_2$ and $\|1\otimes b^{\op}\|_\omega=\|b^*\|_2=\|b\|_2$ for
$a,b\in R$.
\item If $S\subseteq R\odot R^{\op}$ is a unital $*$-subalgebra which is a
finite-dimensional $C^*$-algebra, then $\omega_C|_S$ is a state on $S$, and
\[
\|TY\|_\omega\leqslant\|T\|\,\|Y\|_\omega\qquad(T\in S,\ Y\in R\odot R^{\op}).
\]
\item If $u\in\cU(R)$, then $\omega_{uCu^*}(T)=\omega_C(t_u^*Tt_u)$ for all
$T\in R\odot R^{\op}$.
\item If $\sigma$ is a trace-preserving automorphism of $R$, then
$\omega_{\sigma^{-1}(C)}(a\otimes b^{\op})=\omega_C(\sigma(a)\otimes\sigma(b)^{\op})$
for $a,b\in R$. In particular
$\omega_{\sigma^{-1}(C)}(a\otimes(a^*)^{\op})=\|E_C(\sigma(a))\|_2^2$.
\end{enumerate}
\end{lemma}

\begin{proof}
(1) Clearly $\omega_C(1\otimes 1^{\op})=\tau(1)=1$. Let
$Y=\sum_{i=1}^ka_i\otimes b_i^{\op}$. Then
\[
Y^*Y=\sum_{i,j}a_i^*a_j\otimes(b_i^*)^{\op}b_j^{\op}
=\sum_{i,j}a_i^*a_j\otimes(b_jb_i^*)^{\op},
\]
and therefore
\[
\omega_C(Y^*Y)=\sum_{i,j}\tau\big(E_C(a_i^*a_j)\,b_jb_i^*\big)
=\tau\Big(\sum_{i,j}b_i^*\,E_C(a_i^*a_j)\,b_j\Big).
\]
The matrix $[a_i^*a_j]_{i,j}$ is positive in $M_k(R)$. Since $E_C$ is
completely positive (E1), the matrix $[E_C(a_i^*a_j)]_{i,j}$ is positive in
$M_k(R)$. Hence $\sum_{i,j}b_i^*E_C(a_i^*a_j)b_j\geqslant 0$, and
$\omega_C(Y^*Y)\geqslant 0$. The Cauchy--Schwarz inequality \eqref{eq:CS}
and the triangle inequality for $\|\cdot\|_\omega$ hold for every positive
linear functional on a $*$-algebra.

(2) We have $\omega_C(a^*a\otimes 1)=\tau(E_C(a^*a))=\tau(a^*a)$ and
$\omega_C(1\otimes((b^{\op})^*b^{\op}))=\omega_C(1\otimes(bb^*)^{\op})=\tau(bb^*)$.

(3) Positivity on $S$ follows from (1), since every positive element of $S$
is of the form $Y^*Y$ with $Y\in S$. Let $T\in S$. Since $S$ is a
$C^*$-algebra, $\|T\|^2-T^*T=T_0^*T_0$ for some $T_0\in S$. Then
\[
\|T\|^2\|Y\|_\omega^2-\|TY\|_\omega^2=\omega_C\big(Y^*(\|T\|^2-T^*T)Y\big)
=\omega_C\big((T_0Y)^*(T_0Y)\big)\geqslant 0.
\]

(4) By (E4), $E_{uCu^*}(a)=uE_C(u^*au)u^*$. Hence
\begin{align*}
\omega_{uCu^*}(a\otimes b^{\op})&=\tau\big(uE_C(u^*au)u^*b\big)
=\tau\big(E_C(u^*au)\,u^*bu\big)\\
&=\omega_C\big(u^*au\otimes(u^*bu)^{\op}\big)
=\omega_C\big(t_u^*(a\otimes b^{\op})t_u\big).
\end{align*}

(5) By (E4), $E_{\sigma^{-1}(C)}=\sigma^{-1}E_C\sigma$. Since $\sigma$
preserves $\tau$,
\[
\omega_{\sigma^{-1}(C)}(a\otimes b^{\op})=\tau\big(\sigma^{-1}(E_C(\sigma(a)))\,b\big)
=\tau\big(E_C(\sigma(a))\,\sigma(b)\big)=\omega_C(\sigma(a)\otimes\sigma(b)^{\op}).
\]
The last statement follows from \eqref{eq:omega}.
\end{proof}

\subsection{The numbers $d_n(C,F)$}
For $n\leqslant m$ let
\[
S_{n,m}=R_{[n,m]}\otimes R_{[n,m]}^{\op}\subseteq R\odot R^{\op}.
\]
It is a unital $*$-subalgebra isomorphic to a matrix algebra, and by Lemma
\ref{lem:omega}(3), $\omega_C|_{S_{n,m}}$ is a state. For Cartan subalgebras
$C,F\subseteq R$, define
\begin{equation}\label{eq:dn}
\begin{aligned}
d_{n,m}(C,F)&=\|(\omega_C-\omega_F)|_{S_{n,m}}\|
=\sup\{|\omega_C(T)-\omega_F(T)|\colon T\in S_{n,m},\ \|T\|\leqslant 1\},\\
d_n(C,F)&=\sup_{m\geqslant n}d_{n,m}(C,F).
\end{aligned}
\end{equation}
We record the elementary properties.
\begin{enumerate}
\item[(D1)] $0\leqslant d_{n,m}\leqslant 2$, since $\omega_C$ and $\omega_F$
are states on $S_{n,m}$.
\item[(D2)] $d_{n,m}$ is increasing in $m$, since $S_{n,m}\subseteq S_{n,m+1}$.
Hence $d_n=\lim_{m\to\infty}d_{n,m}$.
\item[(D3)] $d_n$ is decreasing in $n$, since
$S_{n+1,m}\subseteq S_{n,m}$. Hence $\lim_{n\to\infty}d_n(C,F)$ exists.
\item[(D4)] $d_{n,m}$ and $d_n$ are symmetric and satisfy the triangle
inequality.
\item[(D5)] If $t\in R_{[n,m]}$ is a contraction, then
$T=t\otimes(t^*)^{\op}\in S_{n,m}$ has norm $\|t\|\,\|t^*\|\leqslant 1$.
Hence, by \eqref{eq:omega},
\begin{equation}\label{eq:test}
\big|\|E_C(t)\|_2^2-\|E_F(t)\|_2^2\big|\leqslant d_{n,m}(C,F)\leqslant d_n(C,F).
\end{equation}
\end{enumerate}

We need one more tool, the conditional expectation onto the tail.

\begin{lemma}\label{lem:tailexp}
Let $n\geqslant 2$ and let $\cW_n$ be the finite set of all tensors of Weyl
unitaries in $R_{[1,n-1]}$. Then
\[
E_{R_{\geqslant n}}(y)=\frac{1}{|\cW_n|}\sum_{w\in\cW_n}wyw^*\qquad(y\in R).
\]
Consequently
$\|y-E_{R_{\geqslant n}}(y)\|_2\leqslant\max_{w\in\cW_n}\|wy-yw\|_2$.
\end{lemma}

\begin{proof}
Let $\Phi(y)$ be the right-hand side. By \eqref{eq:weyl}, for
$w,w'\in\cW_n$ the product $w'w$ is $\pm$ an element of $\cW_n$, and
$w\mapsto\pm w'w$ is a bijection of $\cW_n$ up to signs. Hence
$w'\Phi(y)w'^*=\Phi(y)$, so $\Phi(y)$ commutes with $\cW_n$. Since $\cW_n$
spans $R_{[1,n-1]}$ (Lemma \ref{lem:weyl}(2)), we get
$\Phi(y)\in R_{[1,n-1]}'\cap R=R_{\geqslant n}$ by \eqref{eq:tailcomm}. For
$y'\in R_{\geqslant n}$ we have
$\tau(\Phi(y)y')=|\cW_n|^{-1}\sum_w\tau(wyy'w^*)=\tau(yy')$, since $y'$
commutes with $w$. This characterizes $E_{R_{\geqslant n}}(y)$. The
inequality follows from
$\|y-wyw^*\|_2=\|yw-wy\|_2$.
\end{proof}

The following lemma shows that the sequence $(d_n)_{n\geqslant 1}$ detects
unitary conjugacy.

\begin{lemma}\label{lem:dn}
Let $C$ and $F$ be Cartan subalgebras of $R$.
\begin{enumerate}
\item If $C\uc F$, then $d_n(C,F)\to 0$ as $n\to\infty$.
\item If $C\nuc F$, then for every $n\geqslant 1$ there are integers
$m_k\geqslant n$ and contractions $a_k\in R_{[n,m_k]}$ such that
\[
\|E_C(a_k)\|_2\longrightarrow 1,\qquad\|E_F(a_k)\|_2\longrightarrow 0.
\]
In particular, $d_n(C,F)\geqslant 1$ for every $n\geqslant 1$.
\end{enumerate}
Consequently, $C\uc F$ if and only if $\lim_nd_n(C,F)=0$, if and only if
$\lim_nd_n(C,F)<1$.
\end{lemma}

\begin{proof}
(1) Let $F=uCu^*$ with $u\in\cU(R)$. By Lemma \ref{lem:omega}(4),
$\omega_F(T)=\omega_C(t_u^*Tt_u)$. Fix $n\geqslant 2$, let $v$ be a unitary
in $R_{[1,n-1]}$, and let $T\in S_{n,m}$ with $\|T\|\leqslant 1$. Since
$R_{[1,n-1]}$ commutes with $R_{[n,m]}$, the unitary $t_v$ commutes with
$T$, and hence $\omega_C(T)=\omega_C(t_v^*t_vT)=\omega_C(t_v^*Tt_v)$.
Therefore
\[
\omega_F(T)-\omega_C(T)=\omega_C(t_u^*Tt_u)-\omega_C(t_v^*Tt_v)
=\omega_C\big((t_u-t_v)^*Tt_u\big)+\omega_C\big(t_v^*T(t_u-t_v)\big).
\]
By \eqref{eq:CS} and Lemma \ref{lem:omega}(3), together with
$\|t_u\|_\omega=\|t_v\|_\omega=1$,
\begin{align*}
|\omega_C((t_u-t_v)^*Tt_u)|&\leqslant\|t_u-t_v\|_\omega\,\|Tt_u\|_\omega
\leqslant\|t_u-t_v\|_\omega,\\
|\omega_C(t_v^*T(t_u-t_v))|&=|\omega_C((T^*t_v)^*(t_u-t_v))|
\leqslant\|T^*t_v\|_\omega\,\|t_u-t_v\|_\omega\leqslant\|t_u-t_v\|_\omega.
\end{align*}
Next we estimate $\|t_u-t_v\|_\omega$. Write
\[
t_u-t_v=Y_1+Y_2,\qquad Y_1=(u-v)\otimes(u^*)^{\op},\qquad
Y_2=v\otimes(u^*-v^*)^{\op}.
\]
Using $((u^*)^{\op})^*(u^*)^{\op}=u^{\op}(u^*)^{\op}=(u^*u)^{\op}=1$ and
$v^*v=1$, we compute
\[
Y_1^*Y_1=(u-v)^*(u-v)\otimes 1,\qquad
Y_2^*Y_2=1\otimes(u-v)^{\op}(u^*-v^*)^{\op}=1\otimes\big((u-v)^*(u-v)\big)^{\op}.
\]
By \eqref{eq:omega}, $\omega_C(c\otimes 1)=\tau(E_C(c))=\tau(c)$ and
$\omega_C(1\otimes c^{\op})=\tau(c)$ for $c\in R$; in other words, both
marginals of $\omega_C$ are equal to $\tau$. Hence
$\|Y_1\|_\omega=\|Y_2\|_\omega=\|u-v\|_2$, and
\[
\|t_u-t_v\|_\omega\leqslant\|Y_1\|_\omega+\|Y_2\|_\omega=2\|u-v\|_2.
\]
Altogether $|\omega_F(T)-\omega_C(T)|\leqslant 4\|u-v\|_2$. Taking the
supremum over $T$ and $m$, we obtain
\[
d_n(C,F)\leqslant 4\inf\{\|u-v\|_2\colon v\in\cU(R_{[1,n-1]})\}.
\]
By Lemma \ref{lem:unitaries}, the right-hand side tends to $0$ as
$n\to\infty$.

(2) Suppose $C\nuc F$ and fix $n\geqslant 1$.

\emph{Step 1: unitaries of $C$ that are almost orthogonal to $F$.} By Lemma
\ref{lem:cartan}, $C\nprec_RF$. By Theorem \ref{thm:popa}, there are
$z_j\in\cU(C)$ such that
\begin{equation}\label{eq:zj}
\|E_F(rz_js)\|_2\longrightarrow 0\qquad(r,s\in R).
\end{equation}

\emph{Step 2: matrix units adapted to $C$.} By Lemma \ref{lem:Peps}, $\cB$
is a Cartan subalgebra of $R$. By Theorem \ref{thm:CFW}, there is an
automorphism $\sigma$ of $R$ with $\sigma(\cB)=C$. Fix $k\geqslant 1$. The
matrix algebra $R_{[1,k]}\cong M_{8^k}(\IC)$ has a system of matrix units
$(e^0_{il})_{i,l}$ whose diagonal $e^0_{ii}$ spans
$B_0^{\otimes k}\subseteq\cB$. Since
$\cB=B_0^{\otimes k}\ot\cB_{>k}$ with
$\cB_{>k}=\bigot_{i>k}B_0\subseteq R_{\geqslant k+1}$, and since
$e^0_{il}(b\otimes b')e^0_{li}=b_l\,e^0_{ii}\otimes b'$ for a diagonal
matrix $b=\sum_lb_le^0_{ll}$ and $b'\in\cB_{>k}$, we have
\[
e^0_{il}\,\cB\,e^0_{li}=\cB e^0_{ii}.
\]
Put $e_{il}=\sigma(e^0_{il})$ and $R_k'=\sigma(R_{[1,k]})$. Then
$(e_{il})$ is a system of matrix units of $R_k'\cong M_{8^k}(\IC)$ with
\begin{equation}\label{eq:mu}
e_{ii}\in C,\qquad e_{il}\,C\,e_{li}=Ce_{ii}.
\end{equation}

\emph{Step 3: a central sequence in $C$.} Define
\[
u_{k,j}=\sum_ie_{i1}z_je_{1i}.
\]
We claim that $u_{k,j}$ is a unitary of $C$ which commutes with $R_k'$.
First, $e_{i1}z_je_{1i}\in e_{i1}Ce_{1i}=Ce_{ii}$ by \eqref{eq:mu}, so
$u_{k,j}\in C$. Second, since $z_j\in C$ commutes with $e_{11}\in C$,
\[
u_{k,j}^*u_{k,j}=\sum_{i,l}e_{i1}z_j^*e_{1i}e_{l1}z_je_{1l}
=\sum_ie_{i1}z_j^*e_{11}z_je_{1i}=\sum_ie_{i1}e_{11}e_{1i}=\sum_ie_{ii}=1,
\]
and $u_{k,j}$ is a unitary because $R$ is finite (or by the same
computation for $u_{k,j}u_{k,j}^*$). Third,
$e_{ab}u_{k,j}=e_{a1}z_je_{1b}=u_{k,j}e_{ab}$ for all $a,b$. Finally, by
\eqref{eq:zj} applied to $r=e_{i1}$, $s=e_{1i}$,
\[
\|E_F(u_{k,j})\|_2\leqslant\sum_i\|E_F(e_{i1}z_je_{1i})\|_2\longrightarrow 0
\qquad(j\to\infty),
\]
because the sum has $8^k$ terms. Choose $j=j(k)$ with
$\|E_F(u_{k,j(k)})\|_2<1/k$ and put $u_k=u_{k,j(k)}$. Then
\begin{equation}\label{eq:uk}
u_k\in\cU(C),\qquad u_k\in(R_k')'\cap R,\qquad\|E_F(u_k)\|_2\longrightarrow 0.
\end{equation}
The sequence $(u_k)$ is \emph{central}: $\|u_ky-yu_k\|_2\to 0$ for every
$y\in R$. Indeed, $\bigcup_kR_k'=\sigma(\bigcup_kR_{[1,k]})$ is
$\|\cdot\|_2$-dense in $R$; given $y\in R$ and $\delta>0$, choose $k_0$ and
$y'\in R_{k_0}'$ with $\|y-y'\|_2<\delta$; for $k\geqslant k_0$ we have
$u_ky'=y'u_k$ and so $\|u_ky-yu_k\|_2\leqslant 2\|y-y'\|_2<2\delta$ by
\eqref{eq:2norm}.

\emph{Step 4: moving into $R_{[n,m]}$.} If $n\geqslant 2$, Lemma
\ref{lem:tailexp} and the centrality of $(u_k)$ give
\[
\|u_k-E_{R_{\geqslant n}}(u_k)\|_2\leqslant\max_{w\in\cW_n}\|wu_k-u_kw\|_2
\longrightarrow 0\qquad(k\to\infty).
\]
If $n=1$, this is trivial since $R_{\geqslant 1}=R$. By
\eqref{eq:martingale} applied to $E_{R_{\geqslant n}}(u_k)$, and since
$E_{R_{[n,m]}}=E_{R_{[n,m]}}E_{R_{\geqslant n}}$ by (E3), we can choose
$m_k\geqslant n$ such that
\[
a_k:=E_{R_{[n,m_k]}}(u_k)\qquad\text{satisfies}\qquad
\|a_k-E_{R_{\geqslant n}}(u_k)\|_2<\frac1k.
\]
Then $a_k\in R_{[n,m_k]}$ is a contraction by (E2) and
$\|a_k-u_k\|_2\to 0$. By (E2) and \eqref{eq:uk},
\begin{align*}
\|E_C(a_k)\|_2&\geqslant\|E_C(u_k)\|_2-\|a_k-u_k\|_2=1-\|a_k-u_k\|_2
\longrightarrow 1,\\
\|E_F(a_k)\|_2&\leqslant\|E_F(u_k)\|_2+\|a_k-u_k\|_2\longrightarrow 0.
\end{align*}
Also $\|E_C(a_k)\|_2\leqslant\|a_k\|_2\leqslant 1$.

\emph{Step 5.} By \eqref{eq:test},
$d_n(C,F)\geqslant\|E_C(a_k)\|_2^2-\|E_F(a_k)\|_2^2\to 1$. Hence
$d_n(C,F)\geqslant 1$.

The last statement of the lemma follows from (1), (2) and (D3).
\end{proof}

\begin{remark}\label{rem:dn-meas}
Let $x\mapsto D_x$ and $y\mapsto D_y'$ be measurable fields of Cartan
subalgebras of $R$ (Section \ref{ss:direct}). Then
$(x,y)\mapsto d_{n,m}(D_x,D_y')$ and $(x,y)\mapsto d_n(D_x,D_y')$ are
measurable. Indeed, $x\mapsto\omega_{D_x}(T)$ is measurable for every
$T\in R\odot R^{\op}$ by \eqref{eq:omega}, and the supremum in
\eqref{eq:dn} can be taken over a countable dense set of $T$ and over
countably many $m$. By Lemma \ref{lem:dn}, the set
$\{(x,y)\colon D_x\uc D_y'\}=\{(x,y)\colon\lim_nd_n(D_x,D_y')=0\}$ is
measurable.
\end{remark}

\section{Spectral gap and constant fibers}\label{sec:gap}

Recall that $H=\langle a,b\rangle\subseteq\Gamma$ acts on $(X,\mu)$ by the
Bernoulli shift. We use the spectral gap of this action to show that the
fibers $D_x$ lie in one unitary conjugacy class.

\begin{lemma}[Spectral gap]\label{lem:sgap}
Let $S=\{a,a^{-1},b,b^{-1}\}$ and $\kappa=(4-2\sqrt 3)^{-1}$. For every
separable Hilbert space $\cH$ and every $f\in L^2(X,\cH)$,
\begin{equation}\label{eq:gap}
\iint_{X\times X}\|f(x)-f(y)\|^2\,d\mu(x)\,d\mu(y)\leqslant\kappa\sum_{h\in S}\int_X\|f(hx)-f(x)\|^2\,d\mu(x).
\end{equation}
\end{lemma}

\begin{proof}
Let $\bar f=\int_Xf\,d\mu\in\cH$ and $f_0=f-\bar f$, so $\int f_0\,d\mu=0$.
Both sides of \eqref{eq:gap} are unchanged when $f$ is replaced by $f_0$.
Expanding the square,
\[
\iint\|f_0(x)-f_0(y)\|^2\,d\mu(x)\,d\mu(y)=2\|f_0\|_2^2-2\Big\|\int f_0\,d\mu\Big\|^2
=2\|f_0\|_2^2.
\]
Let $\pi(h)f=f\circ h^{-1}$ be the Koopman representation of $H$ on
$L^2(X,\cH)\ominus\cH=(L^2(X)\ominus\IC 1)\otimes\cH$. The group
$\Gamma$ is torsion-free, so by Section \ref{ss:bernoulli} the group $H$
acts freely on the nonempty finite subsets of $\Gamma$ and $\pi$ is a
direct sum of copies of the left regular representation $\lambda_H$. By
Theorem \ref{thm:kesten}, the self-adjoint operator
$\sum_{h\in S}\pi(h)$ has norm $2\sqrt 3$. Therefore
\[
\sum_{h\in S}\|\pi(h)f_0-f_0\|_2^2=8\|f_0\|_2^2-2\re\Big\langle\sum_{h\in S}\pi(h)f_0,f_0\Big\rangle
\geqslant(8-4\sqrt 3)\,\|f_0\|_2^2.
\]
Since $S=S^{-1}$ and
$\|\pi(h)f_0-f_0\|_2^2=\int\|f(h^{-1}x)-f(x)\|^2\,d\mu(x)$, we get
\[
2\|f_0\|_2^2\leqslant\frac{2}{8-4\sqrt 3}\sum_{h\in S}\int\|f(hx)-f(x)\|^2\,d\mu(x),
\]
which is \eqref{eq:gap}.
\end{proof}

\begin{lemma}\label{lem:gap}
Let $x\mapsto D_x$ be a measurable field of Cartan subalgebras of $R$ such
that
\[
D_{hx}\uc D_x\qquad(h\in H,\ \aev x\in X).
\]
Then there is a Cartan subalgebra $C\subseteq R$ such that $D_x\uc C$ for
almost every $x\in X$.
\end{lemma}

\begin{proof}
Fix $n\leqslant m$. Let $\rho_x^{n,m}\in S_{n,m}$ be the density matrix of
the state $\omega_{D_x}|_{S_{n,m}}$ with respect to the trace $\Tr$ of the
matrix algebra $S_{n,m}$; see Section \ref{ss:states}. Its matrix entries
are the numbers $\omega_{D_x}(T)$ for matrix units $T$ of $S_{n,m}$, so
$x\mapsto\rho_x^{n,m}$ is measurable by \eqref{eq:omega}. By Section
\ref{ss:states},
\begin{equation}\label{eq:d-rho}
d_{n,m}(D_x,D_y)=\|\rho_x^{n,m}-\rho_y^{n,m}\|_1.
\end{equation}
Let $\cH$ be the Hilbert space $S_{n,m}$ with the Hilbert--Schmidt norm and
let
\[
f(x)=(\rho_x^{n,m})^{1/2}\in\cH,\qquad\|f(x)\|_{HS}=1.
\]
The square root is a continuous function on positive matrices, so $f$ is
measurable and $f\in L^2(X,\cH)$. By \eqref{eq:d-rho}, the second
inequality in \eqref{eq:PS}, the spectral gap inequality \eqref{eq:gap},
and the first inequality in \eqref{eq:PS},
\begin{align}
\iint d_{n,m}(D_x,D_y)^2\,d\mu(x)\,d\mu(y)
&\leqslant 4\iint\|f(x)-f(y)\|_{HS}^2\,d\mu(x)\,d\mu(y)\notag\\
&\leqslant 4\kappa\sum_{h\in S}\int\|f(hx)-f(x)\|_{HS}^2\,d\mu(x)\notag\\
&\leqslant 4\kappa\sum_{h\in S}\int d_{n,m}(D_{hx},D_x)\,d\mu(x)\notag\\
&\leqslant 4\kappa\sum_{h\in S}\int d_n(D_{hx},D_x)\,d\mu(x)=:\gamma_n.
\label{eq:6.3}
\end{align}
The functions are measurable by Remark \ref{rem:dn-meas}. The number
$\gamma_n$ does not depend on $m$. By the monotone convergence theorem and
(D2), letting $m\to\infty$ in \eqref{eq:6.3} gives
\[
\iint d_n(D_x,D_y)^2\,d\mu(x)\,d\mu(y)\leqslant\gamma_n.
\]
For each $h\in S$ and almost every $x$ we have $D_{hx}\uc D_x$, hence
$d_n(D_{hx},D_x)\to 0$ as $n\to\infty$ by Lemma \ref{lem:dn}(1). Since
$0\leqslant d_n\leqslant 2$, the dominated convergence theorem gives
$\gamma_n\to 0$. By (D3), the limit
$d_\infty(x,y)=\lim_nd_n(D_x,D_y)$ exists and
$d_\infty\leqslant d_n$. Hence
\[
\iint d_\infty(x,y)^2\,d\mu(x)\,d\mu(y)\leqslant\gamma_n\longrightarrow 0,
\]
so $d_\infty(x,y)=0$ for almost every $(x,y)\in X\times X$. By Lemma
\ref{lem:dn}(2), $D_x\uc D_y$ for almost every $(x,y)$. By Fubini's
theorem, for almost every $y$ we have $D_x\uc D_y$ for almost every $x$.
Fix such a $y$ for which $D_y$ is a Cartan subalgebra and put $C=D_y$.
\end{proof}

\begin{corollary}\label{cor:C}
Let $D\subseteq N$ be a Cartan subalgebra of $M$. Then there is a Cartan
subalgebra $C\subseteq R$ such that $D_x\uc C$ for almost every $x\in X$ and
\begin{equation}\label{eq:C}
\beta_k(C)\uc C\quad(m_K\text{-a.e. }k\in K),\qquad
\pi_0(C)\uc C,\qquad\pi_1(C)\uc C.
\end{equation}
\end{corollary}

\begin{proof}
By Lemma \ref{lem:fiber}, $(D_x)$ is a measurable field of Cartan
subalgebras with $D_{gx}\uc\theta(g,x)(D_x)$ for all $g\in\Gamma$ and
almost every $x$. By Lemma \ref{lem:alpha}(3), $\theta(h,x)=\id_R$ for
$h\in H$. Hence $D_{hx}\uc D_x$ for $h\in H$, and Lemma \ref{lem:gap} gives
a Cartan subalgebra $C$ with $D_x\uc C$ for almost every $x$.

Let $g\in\{c,s_0,s_1\}$. Since $g$ preserves $\mu$, we also have
$D_{gx}\uc C$ for almost every $x$. Since automorphisms preserve unitary
conjugacy, $\theta(g,x)(D_x)\uc\theta(g,x)(C)$. Combining these with
\eqref{eq:fiber} and \eqref{eq:theta}, we get for almost every $x$
\[
C\uc D_{cx}\uc\beta_{x_e}(D_x)\uc\beta_{x_e}(C),\qquad
C\uc D_{s_jx}\uc\pi_j(D_x)\uc\pi_j(C)\quad(j=0,1).
\]
The second relation is \eqref{eq:C} for $\pi_0,\pi_1$. For the first, let
$K'=\{k\in K\colon\beta_k(C)\uc C\}$. By Lemma \ref{lem:dn} and Lemma
\ref{lem:omega}(5), $K'=\{k\colon\lim_nd_n(C,\beta_k(C))=0\}$ is a
measurable set, and we have shown that $x_e\in K'$ for almost every $x$.
Since the law of the coordinate $x_e$ under $\mu=m_K^\Gamma$ is $m_K$, we
get $m_K(K')=1$.
\end{proof}

\section{Local symmetries}\label{sec:local}

The goal of this section is the following result.

\begin{proposition}\label{prop:local}
Let $C\subseteq R$ be a Cartan subalgebra such that $\beta_k(C)\uc C$ for
$m_K$-almost every $k\in K$. Then $C\uc P_\varepsilon$ for some sequence
$\varepsilon=(\varepsilon_i)_{i\geqslant 1}$ with
$\varepsilon_i\in\{A_0,B_0\}$.
\end{proposition}

Throughout this section, $C$ is as in Proposition \ref{prop:local}.

\subsection{The symplectic space of Weyl labels}
Let
\[
\cV=\bigoplus_{i\geqslant 1}(V\oplus V^*)
\]
be the $\mathbb{Z}/2\mathbb{Z}$-vector space of finitely supported sequences
$p=(v_i,\lambda_i)_{i\geqslant 1}$, and let
$\supp p=\{i\colon(v_i,\lambda_i)\ne 0\}$. For $p=(v_i,\lambda_i)_i$ and
$q=(w_i,\eta_i)_i$ in $\cV$, define
\[
W_p=\bigotimes_iW_{v_i,\lambda_i}\in R,\qquad
[p,q]=\sum_i\big(\lambda_i(w_i)+\eta_i(v_i)\big)\in\FF.
\]
We collect the properties of these objects.
\begin{enumerate}
\item[(W1)] The unitaries $(W_p)_{p\in\cV}$ form an orthonormal basis of
$L^2(R)$, and $\{W_p\colon\supp p\subseteq[n,l]\}$ is an orthonormal basis
of $R_{[n,l]}$. This follows from Lemma \ref{lem:weyl}(2). Hence every
$t\in R_{[n,l]}$ has a unique expansion $t=\sum_pt_pW_p$ with
$\supp p\subseteq[n,l]$, and $\|t\|_2^2=\sum_p|t_p|^2$.
\item[(W2)] By \eqref{eq:weyl}, $W_pW_q=\pm W_{p+q}$ and
\begin{equation}\label{eq:comm}
W_pW_q=(-1)^{[p,q]}W_qW_p.
\end{equation}
\item[(W3)] The form $[\cdot,\cdot]$ is $\mathbb{Z}/2\mathbb{Z}$-bilinear, symmetric, and
$[p,p]=0$; it is a symplectic form on $\cV$. It is \emph{nondegenerate}: if
$u\in\cV$ is nonzero, with component $(w,\eta)\ne 0$ at position $i$, then
$[r,u]=1$ for $r$ supported at $i$ with component $(0,\lambda)$,
$\lambda(w)=1$, if $w\ne 0$, or with component $(v,0)$, $\eta(v)=1$, if
$w=0$. The pairing $[r,u]$ is also defined for an arbitrary (not finitely
supported) sequence $r\in(V\oplus V^*)^{\IN}$ and $u\in\cV$.
\item[(W4)] The group $G=\GL(V)^{\IN}$ acts linearly on $\cV$ by
$(g\cdot p)_i=g_i\cdot(v_i,\lambda_i)=(g_iv_i,\lambda_i\circ g_i^{-1})$. This
action preserves supports and the form:
$[g\cdot p,g\cdot q]=[p,q]$. For a single $g_0\in\GL(V)$ and a position
$i$, we write $g_0^{(i)}\in G$ for the element which is $g_0$ at position
$i$ and the identity elsewhere.
\item[(W5)] For $k=(r,g)\in K$ as in \eqref{eq:Kprod}, Lemma \ref{lem:K0}
applied at every position gives
\begin{equation}\label{eq:betaW}
\beta_k(W_p)=(-1)^{[r,g\cdot p]}\,W_{g\cdot p}\qquad(p\in\cV).
\end{equation}
\item[(W6)] For a sequence $\varepsilon$, let
$E_i^\varepsilon=V_i$ if $\varepsilon_i=A_0$ and $E_i^\varepsilon=V_i^*$ if
$\varepsilon_i=B_0$, where $V_i$ and $V_i^*$ denote the copies of $V$ and
$V^*$ in $\cV$ at position $i$. By \eqref{eq:EWeyl} and \eqref{eq:Eprod},
\begin{equation}\label{eq:EPW}
E_{P_\varepsilon}(W_p)=\begin{cases}W_p&\text{if }p\in\bigoplus_iE_i^\varepsilon,\\
0&\text{otherwise.}\end{cases}
\end{equation}
\end{enumerate}
Define
\begin{align*}
f(p)&=\|E_C(W_p)\|_2^2\in[0,1],\\
m(p)&=\int_K\|E_C(\beta_k(W_p))\|_2^2\,dm_K(k)=\int_Gf(g\cdot p)\,dm_G(g)
\qquad(p\in\cV).
\end{align*}
The last equality follows from \eqref{eq:betaW} and \eqref{eq:Kprod}. Note
that $g\cdot p$ depends only on the finitely many coordinates $g_i$,
$i\in\supp p$, so $m(p)$ is a finite average of values of $f$ over the
$G$-orbit of $p$. Since $m_G$ is invariant,
\begin{equation}\label{eq:m-inv}
m(g\cdot p)=m(p)\qquad(g\in G,\ p\in\cV),\qquad 0\leqslant m(p)\leqslant 1.
\end{equation}

\subsection{Averaging over $K$}
We first show that the average over $K$ is diagonal in the Weyl basis.

\begin{lemma}\label{lem:average}
For every finite sum $t=\sum_pt_pW_p$, we have
\begin{equation}\label{eq:average}
\int_K\|E_C(\beta_k(t))\|_2^2\,dm_K(k)=\sum_p|t_p|^2m(p).
\end{equation}
\end{lemma}

\begin{proof}
Let $k=(r,g)$ with $r\in(V\oplus V^*)^{\IN}$ and $g\in G$. By
\eqref{eq:betaW} and linearity of $g$,
\[
\|E_C(\beta_k(t))\|_2^2=\sum_{p,q}t_p\overline{t_q}\,(-1)^{[r,g\cdot(p+q)]}\,
\ip{E_C(W_{g\cdot p})}{E_C(W_{g\cdot q})}.
\]
Fix $g$ and integrate over $r$ with respect to the Haar measure of the
compact group $(V\oplus V^*)^{\IN}$. For $p\ne q$ we have
$u=g\cdot(p+q)\ne 0$, and $r\mapsto(-1)^{[r,u]}$ is a continuous character
of $(V\oplus V^*)^{\IN}$, which is nontrivial by (W3). The Haar integral of
a nontrivial character is zero. Hence the terms with $p\ne q$ vanish, and
\[
\int_K\|E_C(\beta_k(t))\|_2^2\,dm_K(k)=\sum_p|t_p|^2\int_G\|E_C(W_{g\cdot p})\|_2^2\,dm_G(g)
=\sum_p|t_p|^2m(p).\qedhere
\]
\end{proof}

\begin{lemma}\label{lem:tail}
There is $n\geqslant 1$ such that, for every $l\geqslant n$ and every
contraction $t=\sum_pt_pW_p\in R_{[n,l]}$,
\begin{equation}\label{eq:tail}
\Big|\|E_C(t)\|_2^2-\sum_p|t_p|^2m(p)\Big|<\frac{1}{64}.
\end{equation}
In particular, $|f(p)-m(p)|<1/64$ whenever $\supp p\subseteq[n,\infty)$.
\end{lemma}

\begin{proof}
For almost every $k$ we have $\beta_k(C)\uc C$, hence
$C\uc\beta_k^{-1}(C)$ (apply the automorphism $\beta_k^{-1}$), and both are
Cartan subalgebras. By Lemma \ref{lem:dn}(1),
$d_n(C,\beta_k^{-1}(C))\to 0$ as $n\to\infty$ for almost every $k$. The
functions $k\mapsto d_n(C,\beta_k^{-1}(C))$ are measurable (by Lemma
\ref{lem:omega}(5), $k\mapsto\omega_{\beta_k^{-1}(C)}(T)$ is continuous for
$T\in S_{n,m}$) and bounded by $2$. By the dominated convergence theorem, we
can fix $n$ such that
\[
\int_Kd_n\big(C,\beta_k^{-1}(C)\big)\,dm_K(k)<\frac{1}{64}.
\]
Let $t\in R_{[n,l]}$ be a contraction. By \eqref{eq:test} and Lemma
\ref{lem:omega}(5),
\[
\big|\|E_C(t)\|_2^2-\|E_C(\beta_k(t))\|_2^2\big|
=\big|\omega_C(t\otimes(t^*)^{\op})-\omega_{\beta_k^{-1}(C)}(t\otimes(t^*)^{\op})\big|
\leqslant d_n\big(C,\beta_k^{-1}(C)\big).
\]
Integrating over $k$ and using \eqref{eq:average}, we obtain
\[
\Big|\|E_C(t)\|_2^2-\sum_p|t_p|^2m(p)\Big|
\leqslant\int_K\big|\|E_C(t)\|_2^2-\|E_C(\beta_k(t))\|_2^2\big|\,dm_K(k)<\frac1{64}.
\]
The last statement is the case $t=W_p$.
\end{proof}

\subsection{An invariant isotropic subspace}
Fix $n$ as in Lemma \ref{lem:tail}. Define
\[
\cT=\{p\in\cV\colon\supp p\subseteq[n,\infty),\ m(p)>15/16\},\qquad
\cL=\spn_{\FF}\cT.
\]
By \eqref{eq:m-inv} and since $G$ preserves supports, $\cT$ is
$G$-invariant. Since $G$ acts linearly,
\begin{equation}\label{eq:L-inv}
g\cdot\cL=\cL\qquad(g\in G).
\end{equation}
The next lemma is the only place where we use that $C$ is abelian.

\begin{lemma}\label{lem:isotropic}
We have $[p,q]=0$ for all $p,q\in\cL$.
\end{lemma}

\begin{proof}
Let $p,q\in\cT$. By Lemma \ref{lem:tail},
$f(p)>m(p)-1/64>15/16-1/64=59/64$, and hence by (E2)
\[
\|W_p-E_C(W_p)\|_2^2=1-f(p)<\frac{5}{64}.
\]
The same holds for $q$. Put $x=E_C(W_p)$ and $y=E_C(W_q)$. These are
contractions in the abelian algebra $C$, so $xy=yx$, and
\[
W_pW_q-W_qW_p=(W_p-x)W_q+x(W_q-y)-(W_q-y)W_p-y(W_p-x).
\]
By \eqref{eq:2norm},
\[
\|W_pW_q-W_qW_p\|_2\leqslant 2\|W_p-x\|_2+2\|W_q-y\|_2<4\sqrt{\frac{5}{64}}
=\frac{\sqrt 5}{2}<2.
\]
If $[p,q]=1$, then $W_pW_q-W_qW_p=2W_pW_q$ by \eqref{eq:comm}, which has
$\|\cdot\|_2$-norm $2$. Hence $[p,q]=0$ for $p,q\in\cT$. The general case
follows since $[\cdot,\cdot]$ is bilinear and $\cT$ spans $\cL$.
\end{proof}

For $i\geqslant 1$, recall that $V_i$ and $V_i^*$ are the copies of $V$ and
$V^*$ in $\cV$ at position $i$. The next lemma is pure linear algebra over
$\FF$. It uses $\dim V=3$.

\begin{lemma}\label{lem:linear}
Let $\cL\subseteq\cV$ be a subspace supported in $[n,\infty)$ such that
$g\cdot\cL=\cL$ for all $g\in G$ and $[p,q]=0$ for all $p,q\in\cL$. Then
for every $i\geqslant n$, there is $E_i\in\{V_i,V_i^*\}$ such that
$\cL\subseteq\bigoplus_{i\geqslant n}E_i$.
\end{lemma}

\begin{proof}
Fix $i\geqslant n$. A \emph{transvection} is a map $g=I+t\eta$, that is,
$g(x)=x+\eta(x)t$, where $t\in V$ and $\eta\in V^*$ satisfy $\eta(t)=0$.
Then $g^2=I+2t\eta+\eta(t)\,t\eta=I$ in characteristic $2$, so
$g\in\GL(V)$ and $g^{-1}=g$. Its action on $V\oplus V^*$ is
\begin{equation}\label{eq:transv}
g\cdot(v,\lambda)=(gv,\lambda\circ g)=\big(v+\eta(v)t,\ \lambda+\lambda(t)\eta\big).
\end{equation}
Let $p\in\cL$ have component $(v,\lambda)$ at position $i$.

\emph{Claim 1: if $v\ne 0$, then $V_i\subseteq\cL$.} The kernel of
$\lambda$ has dimension at least $2$, hence at least $4$ elements, so
there is $t\in\ker\lambda$ with $t\notin\{0,v\}$. Over $\FF$, the vectors
$t$ and $v$ are then linearly independent, so there is $\eta\in V^*$ with
$\eta(t)=0$ and $\eta(v)=1$. Let $g=I+t\eta$. By \eqref{eq:transv},
\[
g\cdot(v,\lambda)=(v+t,\lambda).
\]
By \eqref{eq:L-inv}, $g^{(i)}\cdot p\in\cL$, and so
$g^{(i)}\cdot p-p\in\cL$. This is the vector with component $(t,0)$ at
position $i$ and zero elsewhere, with $t\ne 0$. Since $\GL(V)$ acts
transitively on $V\setminus\{0\}$ and $\cL$ is invariant under
$\GL(V)$ at position $i$, all vectors $(t',0)$ at position $i$ lie in
$\cL$. Hence $V_i\subseteq\cL$.

\emph{Claim 2: if $\lambda\ne 0$, then $V_i^*\subseteq\cL$.} The
annihilator $\{\eta\in V^*\colon\eta(v)=0\}$ has dimension at least $2$,
hence at least $4$ elements, so there is $\eta$ with $\eta(v)=0$ and
$\eta\notin\{0,\lambda\}$. Then $\eta$ and $\lambda$ are linearly
independent, so there is $t\in V$ with $\eta(t)=0$ and $\lambda(t)=1$. Let
$g=I+t\eta$. By \eqref{eq:transv},
\[
g\cdot(v,\lambda)=(v,\lambda+\eta).
\]
Hence $g^{(i)}\cdot p-p\in\cL$ is the vector with component $(0,\eta)$ at
position $i$, with $\eta\ne 0$. Since $\GL(V)$ acts transitively on
$V^*\setminus\{0\}$, we get $V_i^*\subseteq\cL$.

\emph{Conclusion.} The subspaces $V_i$ and $V_i^*$ are not both contained
in $\cL$: otherwise, choosing $v\in V$ and $\lambda\in V^*$ with
$\lambda(v)=1$, the vectors $(v,0)$ and $(0,\lambda)$ at position $i$ would
lie in $\cL$ and satisfy $[(v,0),(0,\lambda)]=\lambda(v)=1$, contradicting
the hypothesis. Therefore, by Claims 1 and 2, either no element of $\cL$
has a component with $\lambda\ne 0$ at position $i$, and we put $E_i=V_i$;
or no element of $\cL$ has a component with $v\ne 0$ at position $i$, and
we put $E_i=V_i^*$. (If both hold, either choice works.) In both cases all
components of elements of $\cL$ at position $i$ lie in $E_i$.
\end{proof}

\begin{remark}\label{rem:dim3}
The dimension $3$ is the smallest one for which Lemma \ref{lem:linear}
holds; this is the reason for working with $M_8(\IC)$ rather than
$M_2(\IC)$ or $M_4(\IC)$. If $\dim V=1$, then $\GL(V)$ is trivial and the
line spanned by $(v,\lambda)$ with $v\ne 0\ne\lambda$ is an invariant
isotropic subspace; it corresponds to the third masa of $M_2(\IC)$
generated by the Pauli matrix $XZ$. If $\dim V=2$, for each nonzero $v$ let
$\lambda_v$ be the unique nonzero functional with $\lambda_v(v)=0$. Then
$\{0\}\cup\{(v,\lambda_v)\colon v\ne 0\}$ is a $\GL(V)$-invariant isotropic
subspace of $V\oplus V^*$ of dimension $2$ which is neither $V$ nor $V^*$.
In the proof above, the dimension is used to find
$t\in\ker\lambda\setminus\{0,v\}$.
\end{remark}

\subsection{Proof of Proposition \ref{prop:local}}

\begin{proof}[Proof of Proposition \ref{prop:local}]
By \eqref{eq:L-inv} and Lemma \ref{lem:isotropic}, the subspace $\cL$
satisfies the hypotheses of Lemma \ref{lem:linear}. Let $E_i$
$(i\geqslant n)$ be as in that lemma. Put $\varepsilon_i=A_0$ if $E_i=V_i$
and $\varepsilon_i=B_0$ if $E_i=V_i^*$, and choose $\varepsilon_i$
arbitrarily for $i<n$. Let $P=P_\varepsilon$. Since
$\cT\subseteq\cL\subseteq\bigoplus_{i\geqslant n}E_i$, \eqref{eq:EPW} gives
\begin{equation}\label{eq:TinP}
E_P(W_p)=W_p\qquad(p\in\cT).
\end{equation}
Let $l\geqslant n$ and let $t=\sum_pt_pW_p\in R_{[n,l]}$ be a contraction;
the sum is over $p$ with $\supp p\subseteq[n,l]$. By \eqref{eq:EPW},
$E_P(t)=\sum_{p\colon E_P(W_p)=W_p}t_pW_p$, and so by \eqref{eq:TinP}
\[
\sum_{p\in\cT}|t_p|^2\leqslant\|E_P(t)\|_2^2.
\]
By the definition of $\cT$ and \eqref{eq:m-inv},
\[
m(p)\leqslant 1\quad(p\in\cT),\qquad
m(p)\leqslant\frac{15}{16}\quad(p\notin\cT,\ \supp p\subseteq[n,\infty)).
\]
Therefore
\[
\sum_p|t_p|^2m(p)\leqslant\sum_{p\in\cT}|t_p|^2+\frac{15}{16}\sum_{p\notin\cT}|t_p|^2
=\frac{15}{16}\sum_p|t_p|^2+\frac1{16}\sum_{p\in\cT}|t_p|^2
\leqslant\frac{15}{16}\|t\|_2^2+\frac{1}{16}\|E_P(t)\|_2^2.
\]
By \eqref{eq:tail}, we obtain
\begin{equation}\label{eq:final}
\|E_C(t)\|_2^2\leqslant\frac{15}{16}\|t\|_2^2+\frac{1}{16}\|E_P(t)\|_2^2+\frac{1}{64}
\qquad(t\in R_{[n,l]},\ \|t\|\leqslant 1,\ l\geqslant n).
\end{equation}
Suppose that $C\nuc P$. Both are Cartan subalgebras of $R$ (Lemma
\ref{lem:Peps}). By Lemma \ref{lem:dn}(2), applied with $F=P$ and with the
integer $n$ fixed above, there are contractions $a_k\in R_{[n,m_k]}$ with
$\|E_C(a_k)\|_2\to 1$ and $\|E_P(a_k)\|_2\to 0$. Applying \eqref{eq:final}
to $t=a_k$, using $\|a_k\|_2\leqslant 1$ and letting $k\to\infty$, we get
\[
1\leqslant\frac{15}{16}+0+\frac1{64}=\frac{61}{64},
\]
a contradiction. Hence $C\uc P_\varepsilon$.
\end{proof}

\begin{remark}\label{rem:idea-local}
The idea behind the proof is the following. If $C$ were exactly invariant
under all $\beta_k$, then $E_C$ would commute with all $\Ad W_r$, so each
$E_C(W_p)$ would be a multiple of $W_p$, and $C$ would be spanned by the
Weyl unitaries $W_p$, $p\in\cL_C$, for a maximal isotropic $G$-invariant
subspace $\cL_C$; Lemma \ref{lem:linear} would then identify $C$ with some
$P_\varepsilon$. Under the weaker hypothesis $\beta_k(C)\uc C$, Lemma
\ref{lem:dn}(1) shows that this picture is approximately correct far out
in the tensor product (Lemma \ref{lem:tail}), and Lemma \ref{lem:dn}(2)
shows that the tail determines the unitary conjugacy class.
\end{remark}

\section{Proof of Theorem \ref{thm:main}}\label{sec:proof}

We first classify the product Cartan subalgebras $P_\varepsilon$ up to
unitary conjugacy.

\begin{lemma}\label{lem:product}
We have $P_\varepsilon\uc P_{\varepsilon'}$ in $R$ if and only if
$\varepsilon_i=\varepsilon_i'$ for all but finitely many $i$.
\end{lemma}

\begin{proof}
Suppose that $\varepsilon_i=\varepsilon_i'$ for all $i>m$. Let $\Phi$ be the
Fourier transform of Lemma \ref{lem:weyl}(5), so $\Phi A_0\Phi^*=B_0$ and
$\Phi^*B_0\Phi=A_0$. For $i\leqslant m$ put $\Phi_i=1$ if
$\varepsilon_i=\varepsilon_i'$, $\Phi_i=\Phi$ if
$(\varepsilon_i,\varepsilon_i')=(A_0,B_0)$ and $\Phi_i=\Phi^*$ if
$(\varepsilon_i,\varepsilon_i')=(B_0,A_0)$. Then
$u=\Phi_1\otimes\cdots\otimes\Phi_m\otimes 1\otimes\cdots\in\cU(R)$ maps the
elementary tensors of $P_\varepsilon$ onto those of $P_{\varepsilon'}$, so
$uP_\varepsilon u^*=P_{\varepsilon'}$.

Conversely, suppose that $\varepsilon$ and $\varepsilon'$ differ at
infinitely many positions. Fix $n\geqslant 1$ and choose $i\geqslant n$ with
$\varepsilon_i\ne\varepsilon_i'$. Let $w_0\in\varepsilon_i$ be a Weyl
unitary of trace zero, that is, $w_0=X_v$ with $v\ne 0$ if
$\varepsilon_i=A_0$ and $w_0=Z_\lambda$ with $\lambda\ne 0$ if
$\varepsilon_i=B_0$. Let $w\in R_{[i,i]}$ be the element $w_0$ at position
$i$. By \eqref{eq:Eprod} and \eqref{eq:orth},
\[
E_{P_\varepsilon}(w)=w,\qquad\|E_{P_\varepsilon}(w)\|_2=1,\qquad
E_{P_{\varepsilon'}}(w)=0.
\]
Since $w$ is a contraction in $R_{[n,i]}$, \eqref{eq:test} gives
$d_n(P_\varepsilon,P_{\varepsilon'})\geqslant 1$. This holds for every
$n$. By Lemma \ref{lem:dn}(1), $P_\varepsilon\nuc P_{\varepsilon'}$.
\end{proof}

We next lift unitary conjugacy from the fibers to $M$; see also
\cite[Lemma 2.1]{S}.

\begin{lemma}\label{lem:lift}
Let $D\subseteq N$ be a Cartan subalgebra of $M$. Let $\cQ\subseteq R$ be a
Cartan subalgebra of $R$ such that $Q=Z\ot\cQ$ is a Cartan subalgebra of
$M$ $($for instance $\cQ\in\{\cA,\cB\}$ and $Q\in\{A,B\})$. If
$D_x\uc\cQ$ in $R$ for almost every $x$, then $D\uc Q$ in $M$.
\end{lemma}

\begin{proof}
Suppose that $D\nprec_MQ$. By Theorem \ref{thm:popa}, there are
$u_j\in\cU(D)$ such that $\|E_Q(ru_js)\|_2\to 0$ for all $r,s\in M$. We
apply this to $r,s\in R=1\otimes R\subseteq N$. By parts (2) and (6) of
Proposition \ref{prop:fields}, the restriction of $E_Q$ to $N$ acts
fiberwise by $E_\cQ$. Moreover $(ru_js)(x)=r\,u_j(x)\,s$. Hence, by
\eqref{eq:fiber-norm},
\[
\|E_Q(ru_js)\|_2^2=\int_X\|E_{\cQ}(r\,u_j(x)\,s)\|_2^2\,d\mu(x)\longrightarrow 0
\qquad(r,s\in R).
\]
Let $\cR_0$ be a countable $\|\cdot\|_2$-dense subset of the unit ball of
$R$. A sequence converging to $0$ in $L^1(X)$ has a subsequence converging
to $0$ almost everywhere. By a diagonal argument over the countable set
$\cR_0\times\cR_0$, after passing to a subsequence of $(u_j)$ we get
\[
\|E_{\cQ}(r\,u_j(x)\,s)\|_2\longrightarrow 0\qquad(r,s\in\cR_0,\ \aev x\in X).
\]
By Proposition \ref{prop:fields}(3), $u_j(x)\in\cU(D_x)$ for all $j$ and
almost every $x$. Fix such an $x$. Let $r,s\in(R)_1$ and $\delta>0$, and
choose $r',s'\in\cR_0$ with $\|r-r'\|_2<\delta$ and $\|s-s'\|_2<\delta$. By
(E2) and \eqref{eq:2norm},
\[
\|E_\cQ(ru_j(x)s)-E_\cQ(r'u_j(x)s')\|_2\leqslant\|(r-r')u_j(x)s\|_2+\|r'u_j(x)(s-s')\|_2
<2\delta.
\]
Hence $\|E_\cQ(ru_j(x)s)\|_2\to 0$ for all $r,s\in R$. By Theorem
\ref{thm:popa}, $D_x\nprec_R\cQ$. Since $D_x$ is a Cartan subalgebra of $R$
for almost every $x$ (Lemma \ref{lem:fiber}), Lemma \ref{lem:cartan} gives
$D_x\nuc\cQ$ for almost every $x$, contradicting the hypothesis. Thus
$D\prec_MQ$, and $D\uc Q$ by Lemma \ref{lem:cartan}.
\end{proof}

We are now ready to prove our main theorem.

\begin{proof}[Proof of Theorem \ref{thm:main}]
By Lemma \ref{lem:factor}, $M$ is a type $\II$ factor with separable predual
and $A$, $B$ are Cartan subalgebras of $M$.

\emph{Every Cartan subalgebra is conjugate to $A$ or $B$.} Let $D$ be a
Cartan subalgebra of $M$. By Proposition \ref{prop:intoN}, after replacing
$D$ by a unitary conjugate we may assume that $D\subseteq N$. Let
$C\subseteq R$ be as in Corollary \ref{cor:C}: thus $D_x\uc C$ for almost
every $x$, and \eqref{eq:C} holds. By Proposition \ref{prop:local},
$C\uc P_\varepsilon$ for some sequence $\varepsilon$. By
\eqref{eq:preserve}, \eqref{eq:C} and since automorphisms preserve unitary
conjugacy,
\[
P_{\varepsilon\circ\pi_j}=\pi_j(P_\varepsilon)\uc\pi_j(C)\uc C\uc P_\varepsilon\qquad(j=0,1).
\]
By Lemma \ref{lem:product}, there is $i_0$ such that
\[
\varepsilon_{\pi_0(i)}=\varepsilon_i\quad\text{and}\quad
\varepsilon_{\pi_1(i)}=\varepsilon_i\qquad(i\geqslant i_0).
\]
If $i\geqslant i_0$ is odd, then $\pi_0(i)=i+1$; if $i\geqslant i_0$ is
even, then $\pi_1(i)=i+1$. Hence $\varepsilon_{i+1}=\varepsilon_i$ for all
$i\geqslant i_0$, that is, $\varepsilon$ is eventually constant. By Lemma
\ref{lem:product} again, $P_\varepsilon\uc\cA$ or $P_\varepsilon\uc\cB$, and
so $C\uc\cA$ or $C\uc\cB$. Thus $D_x\uc\cA$ for almost every $x$, or
$D_x\uc\cB$ for almost every $x$. By Lemma \ref{lem:lift}, $D\uc A$ or
$D\uc B$.

\emph{$A$ and $B$ are not conjugate.} Suppose that $A\uc B$ in $M$. By
Proposition \ref{prop:fields}(6), the fibers of $A$ and $B$ are
$A_x=\cA$ and $B_x=\cB$. Corollary \ref{cor:converse} with $D_1=A$ and
$D_2=B$ gives $g\in\Gamma$ and $x\in X$ with
\[
\cB\uc\theta(g,x)(\cA)=\cA\quad\text{in }R,
\]
where the last equality is \eqref{eq:theta-preserve}. This contradicts
Lemma \ref{lem:product}, because the constant sequences $A_0$ and $B_0$
differ at all positions. This completes the proof.
\end{proof}

\section{Proof of Theorem \ref{thm:n}}\label{sec:n}

Fix $n\geqslant 2$ and put $r=n-1\geqslant 1$. For $r=1$ the construction
below is the one of Section \ref{sec:construction}. We modify the
construction as follows.

\subsection{The local algebra and its masas}
Let
\[
V=\bigoplus_{j=1}^rV^{(j)},\qquad V^{(j)}=(\mathbb{Z}/2\mathbb{Z})^3,\qquad
F_l=\bigoplus_{j=1}^lV^{(j)}\qquad(0\leqslant l\leqslant r),
\]
so that $0=F_0\subset F_1\subset\cdots\subset F_r=V$ is a flag in $V$ and
$|V|=8^r$. We identify $V^*=\bigoplus_j(V^{(j)})^*$, where a functional on
$V^{(j)}$ is extended by zero to the other summands. The local algebra is
now $B(\ell^2(V))=M_{8^r}(\IC)$, with unitaries $X_v$, $Z_\lambda$ and Weyl
unitaries $W_{v,\lambda}=X_vZ_\lambda$ for $(v,\lambda)\in V\oplus V^*$
defined as in Section \ref{ss:weyl}. Lemma \ref{lem:weyl}(1),(2) holds with
the same proof: the relations \eqref{eq:weyl} hold and the $64^r$ Weyl
unitaries form an orthonormal basis of $M_{8^r}(\IC)$. We replace $\GL(V)$
by the subgroup of automorphisms of the flag,
\[
G_0=\{g\in\GL(V)\colon gF_l=F_l\ \text{for all }0\leqslant l\leqslant r\},
\qquad K_0=(V\oplus V^*)\rtimes G_0.
\]
Let
\[
F_l^\perp=\{\lambda\in V^*\colon\lambda|_{F_l}=0\},\qquad
\Lambda_l=F_l\oplus F_l^\perp\subseteq V\oplus V^*\qquad(0\leqslant l\leqslant r).
\]
We replace $A_0$ and $B_0$ by the $n=r+1$ algebras
\[
P_l^0=\spn\{W_{v,\lambda}\colon(v,\lambda)\in\Lambda_l\}\subseteq M_{8^r}(\IC)
\qquad(0\leqslant l\leqslant r).
\]
Note that $P_0^0=\spn\{Z_\lambda\}$ is the diagonal algebra and
$P_r^0=\spn\{X_v\}$; for $r=1$ these are $B_0$ and $A_0$.

\begin{lemma}\label{lem:Pl}
\begin{enumerate}
\item Each $P_l^0$ is a masa in $M_{8^r}(\IC)$, and
\begin{equation}\label{eq:EPl}
E_{P_l^0}(W_{v,\lambda})=\begin{cases}W_{v,\lambda}&\text{if }(v,\lambda)\in\Lambda_l,\\
0&\text{otherwise.}\end{cases}
\end{equation}
\item The automorphisms $\Ad(W_pP_g)$, $(p,g)\in K_0$, preserve each
$P_l^0$.
\item If $l<l'$ and $v\in V^{(l')}\setminus\{0\}$, then $X_v\in P_{l'}^0$
and $E_{P_l^0}(X_v)=0$.
\end{enumerate}
\end{lemma}

\begin{proof}
(1) For $(v,\lambda),(w,\eta)\in\Lambda_l$ we have $\lambda(w)=0$ and
$\eta(v)=0$, since $w,v\in F_l$ and $\lambda,\eta$ vanish on $F_l$. By
\eqref{eq:weyl}, the Weyl unitaries labelled by $\Lambda_l$ commute, and
their span is closed under products and adjoints. Hence $P_l^0$ is an
abelian unital $*$-algebra. Its dimension is
$|\Lambda_l|=|F_l|\cdot|F_l^\perp|=8^l\cdot 8^{r-l}=8^r$, so it is a masa
(Example \ref{ex:matrix}). Formula \eqref{eq:EPl} holds because the Weyl
unitaries are an orthonormal basis and $P_l^0$ is spanned by a part of it.

(2) By \eqref{eq:weyl}, $\Ad W_p$ maps each Weyl unitary to $\pm$ itself.
By \eqref{eq:Pg}, $\Ad P_g$ maps $W_{v,\lambda}$ to
$W_{gv,\lambda\circ g^{-1}}$. If $g\in G_0$ and $(v,\lambda)\in\Lambda_l$,
then $gv\in F_l$ and $\lambda\circ g^{-1}$ vanishes on $gF_l=F_l$, so
$(gv,\lambda\circ g^{-1})\in\Lambda_l$.

(3) We have $v\in F_{l'}$, so $(v,0)\in\Lambda_{l'}$, and $v\notin F_l$
since $l<l'$, so $(v,0)\notin\Lambda_l$. Use \eqref{eq:EPl}.
\end{proof}

\subsection{The factor}
We define $R=\bigot_{i\geqslant 1}M_{8^r}(\IC)$, $K=K_0^{\IN}$, $\beta$,
$\pi_0$, $\pi_1$, $\Gamma=\IF_5$, $X=K^\Gamma$, $\theta$, $\alpha$,
$N=L^\infty(X)\ot R$ and $M=N\rtimes_\alpha\Gamma$ exactly as in Section
\ref{sec:construction}, with the new group $K_0$. For a sequence
$\ell=(l_i)_{i\geqslant 1}$ in $\{0,\ldots,r\}$, let
\[
P_\ell=\bigot_{i\geqslant 1}P_{l_i}^0\subseteq R,
\]
and define
\[
\cA^{(l)}=\bigot_{i\geqslant 1}P_l^0,\qquad
A^{(l)}=L^\infty(X)\ot\cA^{(l)}\qquad(0\leqslant l\leqslant r).
\]
Theorem \ref{thm:n} follows from the next result.

\begin{theorem}\label{thm:n-precise}
The crossed product $M$ is a type $\II$ factor with separable predual. The
subalgebras $A^{(0)},\ldots,A^{(r)}$ are Cartan subalgebras of $M$ with
$A^{(l)}\nuc A^{(l')}$ for $l\ne l'$. Moreover, every Cartan subalgebra of
$M$ is unitarily conjugate to some $A^{(l)}$. In particular, $M$ has exactly
$r+1=n$ Cartan subalgebras up to unitary conjugacy.
\end{theorem}

\begin{proof}
We go through the proof of Theorem \ref{thm:main} and indicate the
changes.

\emph{Step 1: the construction.} By Lemma \ref{lem:Pl}(1) and Lemma
\ref{lem:masa-product}, each $P_\ell$ is a masa in $R$; it is normalized
by the finite tensors of Weyl unitaries, so it is a Cartan subalgebra of
$R$, as in Lemma \ref{lem:Peps}. By Lemma \ref{lem:Pl}(2),
\[
\beta_k(P_\ell)=P_\ell,\qquad\pi_j(P_\ell)=P_{\ell\circ\pi_j}\qquad(k\in K,\ j=0,1),
\]
which replaces \eqref{eq:preserve}. Lemma \ref{lem:alpha} holds with the
same proof, with \eqref{eq:theta-preserve} replaced by the identity
$\theta(g,x)(\cA^{(l)})=\cA^{(l)}$, valid for all $l$. Lemma \ref{lem:factor}
holds with the same proof. Hence $M$ is a type $\II$ factor with separable
predual and $A^{(0)},\ldots,A^{(r)}$ are Cartan subalgebras of $M$.

\emph{Step 2: reduction to one Cartan subalgebra of $R$.} The results of
Sections \ref{sec:reduction}, \ref{sec:intervals} and \ref{sec:gap} do not
depend on the size of the local matrix algebra or on the group $K_0$: they
only use Lemma \ref{lem:factor}, the cocycle $\theta$, the fact that
$\theta(h,x)=\id$ for $h\in H$, the Weyl basis of $R_{[1,n-1]}$ (in Lemma
\ref{lem:tailexp}) and the existence of a Cartan subalgebra of $R$ of
product form that is diagonal for a system of matrix units of each
$R_{[1,k]}$ (in Lemma \ref{lem:dn}(2), where $\cB$ is replaced by
$\cA^{(0)}=\bigot_iP_0^0$). Hence, if $D$ is a Cartan subalgebra of $M$,
we may assume $D\subseteq N$, and Corollary \ref{cor:C} gives a Cartan
subalgebra $C\subseteq R$ with $D_x\uc C$ for almost every $x$ and with
\eqref{eq:C}.

\emph{Step 3: the isotropic subspace.} Let
$\cV=\bigoplus_{i\geqslant 1}(V\oplus V^*)$ with the form $[\cdot,\cdot]$
and the unitaries $W_p$ as in Section \ref{sec:local}; properties
(W1)--(W5) hold with $G$ replaced by $G_0^{\IN}$, and \eqref{eq:EPW}
becomes
\begin{equation}\label{eq:EPW-n}
E_{P_\ell}(W_p)=\begin{cases}W_p&\text{if the component of }p\text{ at
each position }i\text{ lies in }\Lambda_{l_i},\\0&\text{otherwise,}\end{cases}
\end{equation}
by \eqref{eq:EPl} and \eqref{eq:Eprod}. Lemmas \ref{lem:average},
\ref{lem:tail} and \ref{lem:isotropic} hold with the same proofs, with $G$
replaced by $G_0^{\IN}$. (The proof of Lemma \ref{lem:average} only uses
the translation part $(V\oplus V^*)^{\IN}$ of $K$ and the nondegeneracy of
the form.) Thus we obtain $n_0\geqslant 1$ such that \eqref{eq:tail} holds
for contractions $t\in R_{[n_0,l]}$, and the subspace
\[
\cL=\spn_{\FF}\cT,\qquad
\cT=\{p\in\cV\colon\supp p\subseteq[n_0,\infty),\ m(p)>15/16\},
\]
satisfies $[\cL,\cL]=0$ and is invariant under $G_0$ acting at any
position $i\geqslant n_0$.

\emph{Step 4: linear algebra.} Fix a position $i\geqslant n_0$. For
$p\in\cL$ with component $(v,\lambda)$ at position $i$, write
$v=\sum_jv^{(j)}$ and $\lambda=\sum_j\lambda^{(j)}$ with
$v^{(j)}\in V^{(j)}$ and $\lambda^{(j)}\in(V^{(j)})^*$. For each $j$, the
group $\GL(V^{(j)})$, acting on $V^{(j)}$ and trivially on the other
summands, is a subgroup of $G_0$. We say that \emph{$\cL$ contains $U$ at
position $i$}, for a subspace $U\subseteq V\oplus V^*$, if all vectors
supported at $i$ with component in $U$ belong to $\cL$.

\emph{Claim 1.} If some $p\in\cL$ has $v^{(j)}\ne 0$ at position $i$, then
$\cL$ contains $V^{(j)}$ at position $i$. Indeed, as in Claim 1 of the
proof of Lemma \ref{lem:linear}, choose $t\in V^{(j)}$ with
$\lambda^{(j)}(t)=0$, $t\notin\{0,v^{(j)}\}$, and
$\eta\in(V^{(j)})^*$ with $\eta(t)=0$ and $\eta(v^{(j)})=1$. The
transvection $g=I+t\eta$ lies in $\GL(V^{(j)})\subseteq G_0$, and by
\eqref{eq:transv}
\[
g\cdot(v,\lambda)=\big(v+\eta(v)t,\lambda+\lambda(t)\eta\big)=(v+t,\lambda),
\]
because $\eta(v)=\eta(v^{(j)})=1$ and $\lambda(t)=\lambda^{(j)}(t)=0$. So
$\cL$ contains the vector $(t,0)$ at position $i$, with
$t\in V^{(j)}\setminus\{0\}$, and by transitivity of $\GL(V^{(j)})$ on
$V^{(j)}\setminus\{0\}$ it contains $V^{(j)}$ at position $i$.

\emph{Claim 2.} If some $p\in\cL$ has $\lambda^{(j)}\ne 0$ at position $i$,
then $\cL$ contains $(V^{(j)})^*$ at position $i$. Indeed, choose
$\eta\in(V^{(j)})^*\setminus\{0,\lambda^{(j)}\}$ with $\eta(v^{(j)})=0$ and
$t\in V^{(j)}$ with $\eta(t)=0$ and $\lambda^{(j)}(t)=1$. For $g=I+t\eta$
we get $g\cdot(v,\lambda)=(v,\lambda+\eta)$, so $\cL$ contains $(0,\eta)$
at position $i$, and we conclude by transitivity of $\GL(V^{(j)})$ on
$(V^{(j)})^*\setminus\{0\}$.

\emph{Claim 3.} Let $l_i$ be the largest $j\in\{1,\ldots,r\}$ such that
$\cL$ contains $V^{(j)}$ at position $i$, and $l_i=0$ if there is no such
$j$. Then $\cL$ contains $F_{l_i}$ at position $i$. Indeed, let $j<l_i$ and
let $T\colon V^{(l_i)}\to V^{(j)}$ be a linear map, extended by zero to
the other summands. Then $T^2=0$, so $I+T$ is invertible, and $I+T$ maps
each $F_l$ into itself (if $l\geqslant l_i$, then
$T(F_l)\subseteq V^{(j)}\subseteq F_l$; if $l<l_i$, then $T$ vanishes on
$F_l$). Hence $I+T\in G_0$. For $t\in V^{(l_i)}$,
\[
(I+T)\cdot(t,0)-(t,0)=(Tt,0).
\]
Since $\cL$ contains $(t,0)$ at position $i$ and is $G_0$-invariant, it
contains $(Tt,0)$ at position $i$. As $T$ and $t$ are arbitrary, $\cL$
contains $V^{(j)}$ at position $i$ for all $j\leqslant l_i$, that is, it
contains $F_{l_i}$.

\emph{Claim 4.} For every $p\in\cL$, the component $(v,\lambda)$ of $p$ at
position $i$ lies in $\Lambda_{l_i}=F_{l_i}\oplus F_{l_i}^\perp$. Indeed,
if $v^{(j)}\ne 0$, then $\cL$ contains $V^{(j)}$ at position $i$ by Claim
1, so $j\leqslant l_i$ by the definition of $l_i$; hence $v\in F_{l_i}$.
Moreover, for every $w\in F_{l_i}$, the vector $q$ with component $(w,0)$
at position $i$ lies in $\cL$ by Claim 3, and $0=[p,q]=\lambda(w)$ since
$[\cL,\cL]=0$. Hence $\lambda\in F_{l_i}^\perp$.

\emph{Step 5: the product form.} Let $\ell=(l_i)_{i\geqslant 1}$ with $l_i$
as in Step 4 for $i\geqslant n_0$ and $l_i=0$ for $i<n_0$. By Claim 4 and
\eqref{eq:EPW-n}, $E_{P_\ell}(W_p)=W_p$ for all $p\in\cT$. The proof of
Proposition \ref{prop:local} now applies verbatim with $P=P_\ell$: the
inequality \eqref{eq:final} holds for contractions $t\in R_{[n_0,l]}$, and
Lemma \ref{lem:dn}(2) gives $C\uc P_\ell$.

\emph{Step 6: classification of the algebras $P_\ell$.} We claim that
$P_\ell\uc P_{\ell'}$ if and only if $l_i=l_i'$ for all but finitely many
$i$. If $l_i=l_i'$ for $i>m$, choose unitaries
$\Phi_i\in M_{8^r}(\IC)$ with $\Phi_iP_{l_i}^0\Phi_i^*=P_{l_i'}^0$ for
$i\leqslant m$ (Example \ref{ex:matrix}); then
$\Phi_1\otimes\cdots\otimes\Phi_m\otimes 1\otimes\cdots$ conjugates
$P_\ell$ onto $P_{\ell'}$. Conversely, if $l_i\ne l_i'$ for infinitely many
$i$, fix $n'\geqslant 1$ and $i\geqslant n'$ with $l_i\ne l_i'$; by
symmetry of $d_{n'}$ we may assume $l_i<l_i'$. Take
$v\in V^{(l_i')}\setminus\{0\}$ and let $w$ be $X_v$ at position $i$. By
Lemma \ref{lem:Pl}(3) and \eqref{eq:Eprod}, $E_{P_{\ell'}}(w)=w$ and
$E_{P_\ell}(w)=0$. By \eqref{eq:test},
$d_{n'}(P_\ell,P_{\ell'})\geqslant 1$ for all $n'$, and
$P_\ell\nuc P_{\ell'}$ by Lemma \ref{lem:dn}(1). So Lemma
\ref{lem:product} holds for the algebras $P_\ell$.

\emph{Step 7: conclusion.} As in the proof of Theorem \ref{thm:main},
\[
P_{\ell\circ\pi_j}=\pi_j(P_\ell)\uc\pi_j(C)\uc C\uc P_\ell\qquad(j=0,1),
\]
so by Step 6 we have $l_{\pi_0(i)}=l_i$ and $l_{\pi_1(i)}=l_i$ for all
large $i$, and therefore $l_{i+1}=l_i$ for all large $i$. Let $l$ be the
eventual value of $\ell$. By Step 6, $C\uc P_\ell\uc\cA^{(l)}$. Hence
$D_x\uc\cA^{(l)}$ for almost every $x$. Lemma \ref{lem:lift} holds with the
same proof (with $\cQ=\cA^{(l)}$ and $Q=A^{(l)}$), and gives
$D\uc A^{(l)}$ in $M$.

Finally, let $l\ne l'$ and suppose that $A^{(l)}\uc A^{(l')}$ in $M$. The
fibers of these algebras are $\cA^{(l)}$ and $\cA^{(l')}$. Corollary
\ref{cor:converse} gives $g$ and $x$ with
$\cA^{(l')}\uc\theta(g,x)(\cA^{(l)})=\cA^{(l)}$ in $R$. This contradicts
Step 6, since the constant sequences $l$ and $l'$ differ at all positions.
Thus $M$ has exactly $r+1=n$ Cartan subalgebras up to unitary conjugacy.
\end{proof}

\begin{remark}
The flag $F_0\subset\cdots\subset F_r$ is what makes the number of classes
equal to $r+1$. If one used the full group $\GL(V)$ for $V=\FF^{3r}$, Lemma
\ref{lem:linear} would leave only the two masas $P_0^0$ and $P_r^0$.
Restricting the local symmetry group to the stabilizer $G_0$ of the flag
allows exactly the $r+1$ invariant maximal isotropic subspaces
$\Lambda_0,\ldots,\Lambda_r$ of $V\oplus V^*$.
\end{remark}

\appendix

\section{List of notation}

\begin{center}
\renewcommand{\arraystretch}{1.15}
\begin{tabular}{@{}p{0.30\textwidth}p{0.66\textwidth}@{}}
$\tau$, $\|\cdot\|_2$, $L^2(M)$ & trace, $2$-norm and standard Hilbert space (Section \ref{ss:tracial})\\
$E_Q$, $e_Q$ & trace-preserving conditional expectation, Jones projection\\
$P\uc Q$ & unitary conjugacy\\
$P\prec_MQ$ & Popa's intertwining (Definition \ref{def:prec})\\
$\cN_Q(D)$ & normalizer of $D$ in $Q$\\
$V=(\mathbb{Z}/2\mathbb{Z})^3$, $V^*$ & local vector space over the field $\mathbb{Z}/2\mathbb{Z}$ and its dual\\
$X_v$, $Z_\lambda$, $W_{v,\lambda}$ & translations, characters, Weyl unitaries (Section \ref{ss:weyl})\\
$A_0$, $B_0$ & masas of $M_8(\IC)$ spanned by the $X_v$, resp.\ the $Z_\lambda$\\
$R$, $R_{[n,m]}$, $R_{\geqslant n}$ & hyperfinite factor $\bigot_iM_8(\IC)$ and its local subalgebras\\
$P_\varepsilon$, $\cA$, $\cB$ & product Cartan subalgebras of $R$\\
$K_0$, $K$, $\beta$ & $(V\oplus V^*)\rtimes\GL(V)$, $K_0^{\IN}$ and its product action on $R$\\
$G$, $m_G$ & $\GL(V)^{\IN}$ and its Haar measure\\
$\pi_0$, $\pi_1$ & the permutations $(1\,2)(3\,4)\cdots$ and $(2\,3)(4\,5)\cdots$\\
$\Gamma$, $H$ & $\IF_5=\langle a,b,c,s_0,s_1\rangle$ and $\langle a,b\rangle$\\
$(X,\mu)$, $Z$ & Bernoulli space $K^\Gamma$ and $L^\infty(X)$\\
$\theta$, $\alpha$ & the cocycle \eqref{eq:theta} and the action \eqref{eq:alpha}\\
$N$, $M$, $U_g$ & $Z\ot R$, $N\rtimes_\alpha\Gamma$ and the canonical unitaries\\
$A$, $B$ & $Z\ot\cA$ and $Z\ot\cB$\\
$D_x$ & fibers of $D\subseteq N$ (Proposition \ref{prop:fields})\\
$\omega_C$, $S_{n,m}$, $d_{n,m}$, $d_n$ & Section \ref{sec:intervals}\\
$\cV$, $[\cdot,\cdot]$, $W_p$ & symplectic space of Weyl labels (Section \ref{sec:local})\\
$f(p)$, $m(p)$, $\cT$, $\cL$ & Section \ref{sec:local}\\
\end{tabular}
\end{center}

\section{AI use declaration}
The author used ChatGPT (OpenAI) to explore the constructions, check calculations and assist in preparing the manuscript. The author takes full responsibility for the contents of this paper.

\end{document}